\RequirePackage{fix-cm}
\documentclass{amsart}
\usepackage[T1]{fontenc}

\usepackage{amssymb}
\usepackage{mathtools}
\usepackage{bm}

\usepackage{mathpazo}
\usepackage{euler}

\usepackage{graphicx}
\usepackage{tikz-cd}
\usepackage{adjustbox}
\usepackage{xcolor}

\usepackage{comment}
\usepackage{enumerate}

\usepackage[a4paper,left=3cm,right=3cm,top=3cm,bottom=3cm]{geometry}
\usepackage{microtype}

\theoremstyle{plain}
\newtheorem{theorem}{Theorem}[section]

\newtheorem{lemma}[theorem]{Lemma}
\newtheorem{corollary}[theorem]{Corollary}

\newtheorem{claim}[theorem]{Claim}

\theoremstyle{definition}

\newtheorem{example}[theorem]{Example}

\theoremstyle{remark}
\newtheorem{remark}[theorem]{Remark}

\renewcommand{\phi}{\varphi}

\newcommand{\Hom}{\text{Hom}}

\newcommand\define{\stackrel{\mathclap{\mbox{\tiny def}}}{=}}

\usepackage{amssymb}
\usepackage{xcolor}
\usepackage{tikz-cd}

\usetikzlibrary{calc, decorations.pathmorphing}

\tikzset{
    curve/.style={
        settings={#1},
        to path={
            (\tikztostart)
            .. controls
            ($(\tikztostart)!\pv{pos}!(\tikztotarget)!
                \pv{height}!270:(\tikztotarget)$)
            and
            ($(\tikztostart)!1-\pv{pos}!(\tikztotarget)!
                \pv{height}!270:(\tikztotarget)$)
            .. (\tikztotarget)\tikztonodes
        }
    },
    settings/.code={
        \tikzset{quiver/.cd,#1}
        \def\pv##1{\pgfkeysvalueof{/tikz/quiver/##1}}
    },
    quiver/.cd,
    pos/.initial=0.35,
    height/.initial=0
}

\tikzset{
    tail reversed/.code={\pgfsetarrowsstart{tikzcd to}},
    2tail/.code={\pgfsetarrowsstart{Implies[reversed]}},
    2tail reversed/.code={\pgfsetarrowsstart{Implies}},
    no body/.style={/tikz/dash pattern=on 0 off 1mm}
}

\usepackage{hyperref}

\hypersetup{
    colorlinks = true,
    linkcolor  = {red!50!black},
    citecolor  = {blue!50!black},
    urlcolor   = {blue!80!black}
}

\providecommand{\KS}{\mathrm{KS}}
\providecommand{\rank}{\operatorname{rank}}

\begin{document}

\title{Arakelov inequalities over higher-dimensional bases and the Kodaira--Spencer map}



\author[Claudio Pfammatter]{Claudio Pfammatter}

%\date{\today}

\address{Chair of Algebraic Geometry, EPFL, Switzerland}

\email{claudio.pfammatter@epfl.ch}

\begin{abstract}
    We establish an Arakelov inequality for semistable families of varieties over higher-dimensional bases whose logarithmic canonical divisor is nef and big. Our inequality incorporates the generic rank of the logarithmic Kodaira--Spencer map through a study of Hilbert functions arising from the Viehweg--Zuo construction. We further establish a strict version of this inequality for non-birationally isotrivial families by developing an argument based on semistability and algebraic group actions. For arbitrary prescribed fiber and base dimensions, we construct families of variation one showing that the coefficient for a logarithmic Kodaira--Spencer map of generic rank one is optimal and that its strict counterpart is asymptotically optimal. As applications, we obtain an explicit upper bound on the volume of the relative canonical divisor and derive inequalities for the degree, mixed intersection numbers, and volume of the CM line bundle.
\end{abstract}

\maketitle

\section{Introduction}

\subsection{Motivation}

Given a smooth projective curve $Y$, a finite subset $S \subseteq Y$, and an integer $g \geq 2$, Shafarevich conjectured that there exist only finitely many isomorphism classes of non-isotrivial smooth families of curves of genus $g$ over $Y \setminus S$. The conjecture was established through the work of Parshin \cite{Parshin_Function_Fields} and Arakelov \cite{Arakelov_Fixed_Degeneracies}. A key ingredient in the proof is a numerical inequality relating the geometry of a family to that of its base, nowadays referred to as the Arakelov inequality. In its classical form, it states that, for a non-isotrivial semistable family $f:X \rightarrow Y$ of curves of genus $g \geq 2$ over a smooth projective curve, one has
$$\deg(f_*\omega_{X/Y}) \leq \frac{g}{2} \cdot \deg(K_Y+S) = \frac{g}{2} \cdot (2g(Y)-2+\#S),$$
where $S$ denotes the reduced discriminant divisor of $f$.

Arakelov inequalities have since been generalized in several directions. Building on Hodge-theoretic methods, Viehweg and Zuo \cite{VZ_Isotriviality,VZ_Numerical_bounds} established analogous inequalities for relative pluricanonical direct images of families of higher-dimensional varieties over curves. Beyond their role in boundedness problems, these inequalities provide restrictions on the existence of non-isotrivial families and are closely related to questions concerning the hyperbolicity of moduli spaces.

The equality case has been studied by Viehweg and Zuo \cite{VZ_Shimura_Curves} in connection with Shimura curves and by M\"oller \cite{Möller_Teichmüller} in connection with Teichm\"uller curves. In contrast, Lu, Yang, and Zuo \cite{LYZ} established a strict Arakelov inequality for non-birationally isotrivial families of varieties of general type over curves, under the assumption that the pluricanonical subsystem under consideration induces a birational map on the general fiber. These results illustrate the geometric significance of equality and motivate the study of both strictness and optimality of Arakelov inequalities.

Another motivation comes from the applications of Arakelov inequalities to the birational geometry of algebraic fiber spaces. In particular, Lu, Tan, and Zuo \cite{LTZ} used Arakelov inequalities over higher-dimensional bases to obtain upper bounds on the volume of the relative canonical divisor. Further developments concerning Arakelov inequalities over higher-dimensional bases can be found in the work of Kov\'acs and Taji \cite{KT_Arakelov}.

The present paper is motivated by the problem of establishing Arakelov inequalities over higher-dimensional bases with explicit coefficients that reflect not only the dimensions of the fibers and the base but also the infinitesimal variation of the family, as measured by the generic rank of the logarithmic Kodaira--Spencer map. We investigate the strictness and optimality of these inequalities and derive applications to the volume of the relative canonical divisor and to numerical invariants of the CM line bundle.

\subsection{Main results}

Throughout this paper, we work over $\mathbb{C}$ and assume that varieties are irreducible. By a family, we mean a proper surjective morphism $f:X \rightarrow Y$ between smooth projective varieties with connected general fiber $F$. Let $S$ be a reduced simple normal crossing divisor on $Y$ containing the discriminant locus of $f$. We denote by $\KS_f$ the logarithmic Kodaira--Spencer map associated with $f$ and by $\rank(\KS_f)$ its generic rank. We say that a family is birationally isotrivial if its fibers over some non-empty open subset of $Y$ are pairwise birational. We compute the slopes of torsion-free coherent sheaves on $Y$ with respect to $(K_Y+S)^{\dim(Y)-1}$.

Our first main result establishes an Arakelov inequality for semistable families over higher-dimensional bases, in which the coefficient depends on the generic rank of the logarithmic Kodaira--Spencer map.

\begin{theorem}
\label{theorem_arakelov_inequality}
    Let $f:X \rightarrow Y$ be a semistable family of $n$-dimensional varieties over an $m$-dimensional base and assume that $K_Y+S$ is nef and big. Let $\nu > 0$ be an integer and let $W \subseteq (f_* \omega_{X/Y}^{\otimes \nu})^{\vee \vee}$ be a nonzero torsion-free coherent subsheaf.

    Then, the inequality
    \begin{equation}
        \label{equation_arakelov_inequality}
        \mu_{K_Y+S}(W) \leq \frac{n \cdot \nu \cdot \rank(\KS_f)}{m \cdot (\rank(\KS_f)+1)} \cdot (K_Y+S)^m
    \end{equation}
    holds.
\end{theorem}

Since $\rank(\KS_f) \leq m$, we obtain in particular the inequality
$$\mu_{K_Y+S}(W) \leq \frac{n \cdot \nu}{m+1} \cdot (K_Y+S)^m.$$
For families whose logarithmic Kodaira--Spencer map is not generically injective, the coefficient in \eqref{equation_arakelov_inequality} gives a strictly better bound. We emphasize that Theorem~\ref{theorem_arakelov_inequality} does not require any assumptions on the Kodaira dimension or the existence of a good minimal model of the general fiber.

As a first application of Theorem~\ref{theorem_arakelov_inequality}, we obtain an upper bound on the volume of the relative canonical divisor.

\begin{corollary}
\label{corollary_volume_relative_canonical}
    Let $f:X \rightarrow Y$ be a semistable family of $n$-dimensional varieties over an $m$-dimensional base, and denote by $F$ its general fiber. Assume that $K_Y+S$ is nef and big.

    Then, the inequality
    $$\mathrm{vol}(\omega_{X/Y}) \leq \left( \frac{n \cdot (n+1) \cdot \rank(\KS_f)}{m \cdot (\rank(\KS_f)+1)} \right)^m \cdot \mathrm{vol}(\omega_F) \cdot (K_Y+S)^m$$
    holds.
\end{corollary}

A version of Corollary~\ref{corollary_volume_relative_canonical} was established by Lu, Tan, and Zuo in \cite{LTZ}. Besides relaxing some of their assumptions, we obtain an explicit expression for the coefficient appearing in the inequality and provide a different proof based on Fujita's approximation theorem.

A further application of Theorem~\ref{theorem_arakelov_inequality} concerns the CM line bundle associated with a family of canonically polarized varieties. Recall that, with the normalization used in \cite{Patakfalvi_Xu_CM}, its first Chern class is given by
$$c_1(\lambda_{\mathrm{CM}}) = f_*(K_{X/Y}^{n+1}).$$
Since for families of canonically polarized varieties the generic rank of the logarithmic Kodaira--Spencer map coincides with the variation of the family, the resulting inequalities can be expressed in terms of $\mathrm{var}(f)$.

\begin{corollary}
\label{corollary_degree_CM_line_bundle}
    Let $f:X \rightarrow Y$ be a semistable family of $n$-dimensional varieties over an $m$-dimensional base, and denote by $F$ its general fiber. Assume that the family is canonically polarized and that $K_Y+S$ is nef and big.

    Then, the inequality
    $$c_1(\lambda_{\mathrm{CM}}).(K_Y+S)^{m-1} \leq \frac{n \cdot (n+1) \cdot \mathrm{var}(f)}{m \cdot (\mathrm{var}(f)+1)} \cdot \mathrm{vol}(K_F) \cdot (K_Y+S)^m$$
    holds.
\end{corollary}

Assuming in addition that the CM line bundle is nef, we can extend the preceding bound to all mixed intersection numbers of $c_1(\lambda_{\mathrm{CM}})$ and $K_Y+S$. In particular, we obtain an upper bound on the volume of the CM line bundle.

\begin{corollary}
\label{corollary_volume_CM_line_bundle}
    Let $f:X \rightarrow Y$ be a semistable family of $n$-dimensional varieties over an $m$-dimensional base, and denote by $F$ its general fiber. Assume that the family is canonically polarized, that $\lambda_{\mathrm{CM}}$ is nef, and that $K_Y+S$ is nef and big.

    Then, the inequalities
    $$c_1(\lambda_{\mathrm{CM}})^j.(K_Y+S)^{m-j} \leq \left( \frac{n \cdot (n+1) \cdot \mathrm{var}(f)}{m \cdot (\mathrm{var}(f)+1)} \cdot \mathrm{vol}(K_F) \right)^j \cdot (K_Y+S)^m$$
    hold for all $1 \leq j \leq m$. In particular, the inequality
    $$\mathrm{vol}(\lambda_{\mathrm{CM}}) \leq \left( \frac{n \cdot (n+1) \cdot \mathrm{var}(f)}{m \cdot (\mathrm{var}(f)+1)} \cdot \mathrm{vol}(K_F) \right)^m \cdot (K_Y+S)^m$$ holds.
\end{corollary}

In view of the positivity properties of the CM line bundle on the moduli space of KSBA-stable varieties established in \cite{Patakfalvi_Xu_CM}, the preceding corollaries provide upper bounds on numerical invariants associated with the corresponding moduli maps.

We now turn to the question of when equality can occur in \eqref{equation_arakelov_inequality}. Our second main result generalizes the strict Arakelov inequality established by Lu, Yang, and Zuo in \cite{LYZ} for families over curves to families over higher-dimensional bases. More precisely, we show that equality cannot occur for non-birationally isotrivial families if the pluricanonical subsystem determined by $W$ induces a birational map on the general fiber.

\begin{theorem}
\label{theorem_strict_arakelov_inequality}
    Let $f:X \rightarrow Y$ be a semistable family of $n$-dimensional varieties over an $m$-dimensional base. Assume that $f$ is not birationally isotrivial and that $K_Y+S$ is nef and big. Let $\nu > 0$ be an integer and let $W \subseteq (f_*\omega_{X/Y}^{\otimes \nu})^{\vee\vee}$ be a nonzero torsion-free coherent subsheaf. Choose a big open subset $Y^\circ \subseteq Y$ over which $W$ is locally free and $f_*\omega_{X/Y}^{\otimes \nu}$ agrees with its reflexive hull. Assume that the evaluation map
    $$f^*(W|_{Y^\circ}) \rightarrow \omega_{X/Y}^{\otimes \nu}|_{f^{-1}(Y^\circ)}$$
    induces a rational $Y^\circ$-map
    $$\eta:f^{-1}(Y^\circ) \dashrightarrow \mathbb{P}_{Y^\circ}(W|_{Y^\circ})$$
    that is birational onto its image.

    Then, the strict inequality
    \begin{equation}
        \label{equation_strict_arakelov_inequality}
        \mu_{K_Y+S}(W) < \frac{n \cdot \nu \cdot \rank(\KS_f)}{m \cdot (\rank(\KS_f)+1)} \cdot (K_Y+S)^m
    \end{equation}
    holds.
\end{theorem}

Unlike in the case of a one-dimensional base, nefness and bigness of $K_Y+S$ do not follow from the other assumptions of Theorem~\ref{theorem_strict_arakelov_inequality}. We show that the strict Arakelov inequality may fail if these positivity assumptions are omitted. Moreover, for families over surfaces admitting a birational pluricanonical subsystem, we show that, under the remaining assumptions, nefness and bigness of $K_Y+S$ are not only sufficient but also necessary for the strict Arakelov inequality to hold for all such subsystems.

Finally, having established the Arakelov inequality and its strict version, it is natural to ask whether the coefficients appearing in these inequalities can be improved. Our third main result shows that this is not possible for families of variation one, regardless of the dimensions of the fibers and the base. While equality in \eqref{equation_arakelov_inequality} can be attained for every pluricanonical exponent, the coefficient in \eqref{equation_strict_arakelov_inequality} is optimal in an asymptotic sense.

\begin{theorem}
\label{theorem_arakelov_optimality}
    For every pair of integers $n > 0$ and $m > 0$, there exists a semistable family $f:X \rightarrow Y$ of $n$-dimensional varieties over an $m$-dimensional base such that $K_Y+S$ is ample and $\rank(\KS_f)=\mathrm{var}(f)=1$, for which the following hold:
    \begin{enumerate}[i)]
        \item For every integer $\nu > 0$, there exists a nonzero torsion-free coherent subsheaf
        $$W_{\leq,\nu} \subseteq f_* \omega_{X/Y}^{\otimes \nu}$$
        attaining equality in the Arakelov inequality of Theorem \ref{theorem_arakelov_inequality}, i.e.,
        $$\mu_{K_Y+S}(W_{\leq,\nu}) = \frac{n \cdot \nu}{2m} \cdot (K_Y+S)^m.$$

        \item There exists a sequence of nonzero torsion-free coherent subsheaves
        $$W_{<,\nu} \subseteq f_* \omega_{X/Y}^{\otimes \nu}, \qquad \nu > 2,$$
        satisfying the hypotheses of Theorem \ref{theorem_strict_arakelov_inequality} and asymptotically attaining equality in the strict Arakelov inequality, in the sense that
        $$\lim_{\nu \rightarrow \infty} \frac{\mu_{K_Y+S}(W_{<,\nu})}{\nu} = \frac{n}{2m} \cdot (K_Y+S)^m.$$
    \end{enumerate}
    In particular, the coefficient at $\rank(\KS_f)=1$ in Theorem \ref{theorem_arakelov_inequality} and Theorem \ref{theorem_strict_arakelov_inequality} is optimal, already among families of variation one.
\end{theorem}

The construction underlying Theorem~\ref{theorem_arakelov_optimality} is based on families of curves coming from Teichm\"uller curves and generalizes the construction sketched in \cite{LYZ} to arbitrary fiber and base dimensions. We emphasize that both optimality statements are established using the same family $f:X \rightarrow Y$, independently of the pluricanonical exponent $\nu$.

\subsection{Strategy}

We briefly explain the ideas underlying the proofs of our three main theorems.

The proof of Theorem~\ref{theorem_arakelov_inequality} is based on the method developed by Viehweg and Zuo in \cite{VZ_Base_spaces,VZ_Numerical_bounds}. As in \cite{LYZ}, we first reduce the problem of bounding the slope of $W$ to that of bounding the degree of a line bundle $L$. To carry out this reduction over a higher-dimensional base, we use the logarithmic fiber product construction of \cite{Park_Logarithmic_base_change}. We then construct the deformation Higgs sheaf associated with the resulting family and compare it with the system of Hodge bundles of a cyclic cover.

The main difference between the case of a one-dimensional base and that of a higher-dimensional base lies in the structure of the Higgs subsheaf $H$ generated by $L$. While over a curve every nonzero graded piece of $H$ has rank one, this is no longer the case over a higher-dimensional base. Denoting by $x_q$ the rank of the $q$-th graded piece of $H$ and by $\ell$ the largest index for which $x_\ell \neq 0$, we obtain from the nonpositivity of the degree of $H$, which follows from Simpson's theory \cite{Simpson_Harmonic_Bundles}, and the semistability of the logarithmic tangent sheaf the inequality
$$\deg(L) \leq \frac{\sum_{q=0}^\ell qx_q}{\sum_{q=0}^\ell x_q} \cdot \mu_{K_Y+S}(\Omega_Y^1(\log S)).$$
It thus remains to bound the weighted average appearing on the right-hand side. To this end, we observe that the action of the logarithmic tangent sheaf on the generic fiber of $H$ factors through the quotient by the kernel of the logarithmic Kodaira--Spencer map of the original family. Consequently, $q \mapsto x_q$ is the Hilbert function of a graded quotient of a polynomial ring in $\rank(\KS_f)$ variables. Applying Theorem~2.1 of \cite{Boij_Smith_Hilbert}, we obtain
$$\frac{\sum_{q=0}^\ell qx_q}{\sum_{q=0}^\ell x_q} \leq \frac{\ell \cdot \rank(\KS_f)}{\rank(\KS_f)+1},$$
from which the coefficient in Theorem~\ref{theorem_arakelov_inequality} follows.

To prove Theorem~\ref{theorem_strict_arakelov_inequality}, we argue by contradiction and assume that equality holds in the Arakelov inequality. As in \cite{LYZ}, we first use Theorem~\ref{theorem_arakelov_inequality} to show that $W$ is semistable and that, for every integer $d > 0$, the kernel of the multiplication map
$$m_d:\mathrm{Sym}^{[d]}(W) \rightarrow (f_*\omega_{X/Y}^{\otimes d\nu})^{\vee\vee}$$
is, whenever nonzero, a semistable subsheaf of $\mathrm{Sym}^{[d]}(W)$ of the same slope. In \cite{LYZ}, the authors use Simpson's correspondence \cite{Simpson_Higgs} to deduce from this observation that the family is birationally isotrivial. Their argument does not directly extend to higher-dimensional bases due to an additional numerical vanishing condition on the second Chern character.

We therefore adopt a different approach, inspired by \cite{VZ_Numerical_bounds}. For a sufficiently large integer $d$, the kernel of $m_d$ determines the images of the general fibers under the birational rational map induced by $W$. Upon identifying the fibers of $W$ with $\mathbb{C}^r$, where $r = \mathrm{rank}(W)$, these kernels determine points in a Grassmannian, well-defined up to the action of $\mathrm{GL}_r(\mathbb{C})$. It thus suffices to show that the corresponding orbits coincide over a suitable dense open subset of $Y$. Using the Plücker embedding and the above computation of slopes, we associate to homogeneous polynomials on the ambient vector space global sections of certain semistable reflexive sheaves of slope zero. We then use a consequence of semistability, namely that the evaluation of global sections of such a sheaf at a general point is injective, to show that the orbits are constant over a dense open subset of $Y$. This implies that the general fibers of $f$ are birational to one another, contradicting our assumption that $f$ is not birationally isotrivial.

Finally, the proof of Theorem~\ref{theorem_arakelov_optimality} is based on the construction sketched in \cite{LYZ}. We start with a non-isotrivial semistable family of curves $g:T \rightarrow B$ coming from a Teichm\"uller curve. By \cite{Möller_Teichmüller}, there exists a line subbundle $L \subseteq g_*\omega_{T/B}$ satisfying
$$\deg(L) = \frac{1}{2}\deg(K_B+S_B).$$
Taking powers of $L$ yields subsheaves of the pluricanonical direct images attaining equality in the Arakelov inequality for every integer $\nu > 0$. To establish asymptotic optimality of the strict Arakelov inequality, we instead consider the subsheaves
$$L^{\otimes(\nu-3)} \otimes g_*\omega_{T/B}^{\otimes 3} \subseteq g_*\omega_{T/B}^{\otimes \nu}, \qquad \nu > 2.$$
The associated rational maps are birational onto their images, and the slopes of these subsheaves differ from the upper bound in the Arakelov inequality by a constant independent of $\nu$. To obtain families of arbitrary fiber and base dimensions, we first consider a suitable resolution of the $n$-fold self-fiber product of $T$ over $B$ and then take products with fixed curves of genus at least two. The resulting families have variation one, and an explicit computation of the slopes of the corresponding subsheaves yields the desired optimality statements.

\subsection{Organization}

After recalling some definitions and conventions in Section~\ref{section_preliminaries}, we prove Theorem~\ref{theorem_arakelov_inequality} in Section~\ref{section_Arakelov}. Section~\ref{section_applications} is devoted to applications to the volume of the relative canonical divisor and to the CM line bundle. In Section~\ref{section_strict_Arakelov}, we prove Theorem~\ref{theorem_strict_arakelov_inequality} and discuss the necessity of the positivity assumptions. Finally, we prove Theorem~\ref{theorem_arakelov_optimality} in Section~\ref{section_optimality}.

\subsection{Outlook}

Theorem~\ref{theorem_arakelov_optimality} establishes the optimality of the coefficient in \eqref{equation_arakelov_inequality} and the asymptotic optimality of the coefficient in \eqref{equation_strict_arakelov_inequality} among semistable families of variation one with arbitrary prescribed fiber and base dimensions. It remains to determine whether these coefficients are optimal for families with $\rank(\KS_f)>1$ or whether they can be improved in this setting. More generally, it would be interesting to characterize the families for which equality holds in \eqref{equation_arakelov_inequality}. The proof of Theorem~\ref{theorem_arakelov_inequality} provides some restrictions on such families. In particular, equality imposes strong conditions on the length of the Higgs subsheaf generated by the initial line and on the Hilbert function determined by the ranks of its graded pieces. Understanding the geometric implications of these conditions could lead to a characterization of families attaining equality.

Theorem~\ref{theorem_strict_arakelov_inequality} generalizes Theorem~1.6 of \cite{LYZ} to families over higher-dimensional bases. In Conjecture~1.7 of loc. cit., the authors conjectured that the birationality assumption can be replaced by the condition $\mathrm{rank}(W) \geq 2$. The case $n=1$ and $\nu=1$ was established by Viehweg and Zuo \cite{VZ_Numerical_bounds}. Recently, Hu, L\"u, and Zuo \cite{HLZ_Maximal_Destabilization} proved the conjecture in the following more general form.

\begin{theorem}[{\cite[Theorem~A]{HLZ_Maximal_Destabilization}}]
    Let $f:X \rightarrow Y$ be a semistable family of $n$-dimensional varieties over a smooth projective curve and assume that $\deg(K_Y+S)>0$. Let $\nu > 0$ be an integer and let $W \subseteq f_*\omega_{X/Y}^{\otimes \nu}$ be a coherent subsheaf with $\mathrm{rank}(W) \geq 2$.

    Then, the strict inequality
    $$\mu(W) < \frac{n \cdot \nu}{2} \cdot \deg(K_Y+S)$$
    holds.
\end{theorem}

This raises the question of whether the birationality assumption in Theorem~\ref{theorem_strict_arakelov_inequality} can be replaced by the condition $\mathrm{rank}(W) \geq 2$.

Another direction is to relax the semistability assumption. In particular, one may ask whether analogous inequalities hold for families whose singular fibers have normal crossing support but are not necessarily reduced, either by working with logarithmic relative pluricanonical bundles or by introducing correction terms accounting for the multiplicities of the fiber components.

Finally, a more birationally flexible formulation of the Arakelov inequalities remains desirable. Since the generic rank of the Kodaira--Spencer map is not birationally invariant, one may seek a coefficient expressed in terms of a birational invariant of the family, such as its variation. Further directions include weakening the smoothness assumptions on the total space and the base and extending the inequalities to families of pairs. Recent work of Shentu \cite{Shentu_Arakelov_Pairs} already goes in the latter direction, raising the question of whether our rank-dependent estimate and its strict version admit analogues in this more general setting.

\subsection*{Acknowledgements}

The author would like to thank his advisor Zsolt Patakfalvi for numerous fruitful discussions and continuous guidance throughout this project.

\subsection*{AI disclosure}

The author acknowledges the use of ChatGPT-6.2 Astra for assistance with formatting, stylistic refinement, language editing, and learning during the preparation of this manuscript. The author has reviewed all generated text and takes full responsibility for the mathematical content and conclusions presented herein.

\section{Preliminaries}
\label{section_preliminaries}

\medskip
\noindent\emph{Families.}
By a family, we mean a proper surjective morphism $f:X \rightarrow Y$ between smooth projective varieties with connected general fiber $F$. We write $$m \define \dim(Y), \qquad n \define \dim(F)$$ and assume that $m,n > 0$. We denote by $S$ a reduced simple normal crossing divisor on $Y$ containing the discriminant locus of $f$ and set $$\Delta \define (f^{-1}S)_{\mathrm{red}}.$$

We say that a family $f:X \rightarrow Y$ is semistable if, locally in the analytic topology around every point $x \in X$, there exist coordinates $x_1,\ldots,x_{n+m}$ on $X$ and coordinates $y_1,\ldots,y_m$ on $Y$ such that $f$ is given by
$$y_i = \prod_{j=a_{i-1}+1}^{a_i} x_j, \qquad 1 \leq i \leq m,$$
for some integers $0=a_0<a_1<\cdots<a_m\leq n+m$.

An open subset $Y^\circ \subseteq Y$ is called big if $\mathrm{codim}(Y \setminus Y^\circ) \geq 2$. We say that a family $f:X \rightarrow Y$ is semistable in codimension one on the base if there exists a big open subset $Y^\circ \subseteq Y$ over which $f$ is semistable. Throughout this paper, when referring to a semistable family, we only require semistability in codimension one on the base. In particular, over $Y^\circ$, we have
$$f^*S = (f^{-1}S)_{\mathrm{red}} = \Delta.$$

We say that a family $f:X \rightarrow Y$ is canonically polarized if $f$ is flat and the relative canonical divisor $K_{X/Y}$ is relatively ample.

\medskip
\noindent\emph{Logarithmic Kodaira--Spencer map and variation.}
Over a suitable big open subset of $Y$, the logarithmic cotangent sequence
$$0 \rightarrow f^*\Omega_Y^1(\log S) \rightarrow \Omega_X^1(\log\Delta) \rightarrow \Omega_{X/Y}^1(\log\Delta) \rightarrow 0$$
is a short exact sequence of locally free sheaves. Dualizing this sequence and applying $f_*$, we obtain the logarithmic Kodaira--Spencer map
$$\KS_f:T_Y(-\log S) \rightarrow R^1f_*T_{X/Y}(-\log\Delta),$$
where $T_{X/Y}(-\log\Delta)$ denotes the dual of $\Omega_{X/Y}^1(\log\Delta)$. We denote the generic rank of $\KS_f$ by $\rank(\KS_f)$. In particular, we have $0 \leq \rank(\KS_f) \leq m$. Note that $\rank(\KS_f)$ coincides with the generic rank of the usual Kodaira--Spencer map over the smooth locus of $f$.

Following Section~1 of \cite{Kawamata_Minimal_Models}, we denote by $\mathrm{var}(f)$ the variation of $f$, i.e., the smallest transcendence degree over $\mathbb{C}$ of a subfield $\mathbb{C} \subseteq K \subseteq \overline{\mathbb{C}(Y)}$ over which a birational model of the geometric generic fiber of $f$ can be defined. A family $f:X \rightarrow Y$ is called birationally isotrivial if there exists a variety $F_0$ defined over $\mathbb{C}$ such that the geometric generic fiber of $f$ is birational to
$$F_0 \times_{\operatorname{Spec}(\mathbb{C})} \operatorname{Spec}(\overline{\mathbb{C}(Y)}).$$
Equivalently, the fibers of $f$ over some non-empty open subset of $Y$ are pairwise birational (see Theorem~1.1 of \cite{BBvB_Birationally_Isotrivial}). In particular, $f$ is birationally isotrivial if and only if $\mathrm{var}(f)=0$.

For families of canonically polarized varieties, the generic rank of the logarithmic Kodaira--Spencer map coincides with the variation of the family, i.e., $\rank(\KS_f)=\mathrm{var}(f)$ (see Lemma~7.1 and Theorem~7.2 of \cite{Kawamata_Minimal_Models}; see also the discussion following Theorem-Definition~3.16 of \cite{Taji_Birational_Geometry}). In general, however, these two invariants need not coincide.

\medskip
\noindent\emph{Degrees and slopes.}
Let $W$ be a nonzero torsion-free coherent sheaf on a smooth projective variety $Y$ and let $D$ be a divisor on $Y$. We define the determinant of $W$ by
$$\det W \define \left(\bigwedge^{\mathrm{rank}(W)} W\right)^{\vee\vee}.$$
The degree and slope of $W$ with respect to $D^{m-1}$ are defined by
$$\deg_D(W) \define c_1(W).D^{m-1} \qquad \text{and} \qquad \mu_D(W) \define \frac{\deg_D(W)}{\mathrm{rank}(W)},$$
respectively, where $c_1(W) \define c_1(\det W)$. We say that $W$ is semistable with respect to $D^{m-1}$ if
$$\mu_D(W') \leq \mu_D(W)$$
for every nonzero coherent subsheaf $W' \subseteq W$ of strictly smaller rank.

Unless otherwise stated, we compute degrees and slopes with respect to $(K_Y+S)^{m-1}$ and omit the subscript $K_Y+S$ from the notation.

Since the determinant of a torsion-free coherent sheaf is determined by its restriction to a big open subset of $Y$, replacing such a sheaf by its reflexive hull does not affect its degree or slope.

\medskip
\noindent\emph{Reflexive powers.}
For a coherent sheaf $W$ and an integer $d > 0$, we write
$$W^{[d]} \define (W^{\otimes d})^{\vee\vee} \qquad \text{and} \qquad \mathrm{Sym}^{[d]}(W) \define (\mathrm{Sym}^d(W))^{\vee\vee}$$
for its reflexive tensor and symmetric powers, respectively. For a closed point $y \in Y$, we denote by $W(y)$ the fiber of $W$ over $y$.

\medskip
\noindent\emph{Volumes.}
Let $L$ be a line bundle on a projective variety $Z$ of dimension $N$. The volume of $L$ is defined by
$$\mathrm{vol}(L) \define \limsup_{\nu \rightarrow \infty} \frac{h^0(Z,L^{\otimes \nu})}{\nu^N/N!}.$$
Recall that $L$ is big if and only if $\mathrm{vol}(L)>0$. Moreover, if $L$ is nef, then asymptotic Riemann--Roch (see Corollary~1.4.41 of \cite{Lazarsfeld_Positivity_I}) yields
$$\mathrm{vol}(L)=c_1(L)^N.$$
We use the notation $\mathrm{vol}(D)$ for the volume of a Cartier divisor $D$, defined as the volume of its associated line bundle. The volume extends to $\mathbb{Q}$-Cartier divisors by homogeneity.

\medskip
\noindent\emph{Projective bundles.}
For a locally free sheaf $W$ on a variety $Y$, we adopt the convention that the projective bundle $\mathbb{P}_Y(W)$ parametrizes one-dimensional quotients of the fibers of $W$. In particular, denoting by $\pi:\mathbb{P}_Y(W) \rightarrow Y$ the natural projection, we have
$$\pi_*\mathcal{O}_{\mathbb{P}_Y(W)}(d) \cong \mathrm{Sym}^d(W)$$
for every integer $d \geq 0$.

\section{The Arakelov inequality over a higher-dimensional base}
\label{section_Arakelov}

In this section, we establish the Arakelov inequality for a semistable family $f:X \rightarrow Y$ of $n$-dimensional varieties over an $m$-dimensional base. We first reduce to the line bundle case using the logarithmic fiber product construction of \cite{Park_Logarithmic_base_change}. For the convenience of the reader, we then recall the construction of the deformation Higgs sheaf associated with the resulting family and its comparison with the system of Hodge bundles of a cyclic cover, following the exposition in Section~2 of \cite{LYZ}.

While over a curve every nonzero graded piece of the Higgs subsheaf generated by the initial line has rank one, in our setting the ranks of these pieces form the Hilbert function of a graded module. We use the Kodaira--Spencer map of the original family to bound the number of variables acting on this module and then apply Theorem~2.1 of \cite{Boij_Smith_Hilbert} to obtain the coefficient in Theorem~\ref{theorem_arakelov_inequality}.

\begin{proof}[Proof of Theorem~\ref{theorem_arakelov_inequality}]
Recall that we compute the degrees of all nonzero torsion-free sheaves on $Y$ with respect to $K_Y+S$, which is assumed to be nef and big. Write $\Delta\define(f^{-1}S)_{\mathrm{red}}$ and set $k \define \rank(\KS_f)$, the generic rank of the logarithmic Kodaira--Spencer map
\[
    \KS_f:T_Y(-\log S)\longrightarrow
    R^1f_*T_{X/Y}(-\log\Delta).
\]
We prove the inequality \eqref{equation_arakelov_inequality} for every nonzero torsion-free coherent subsheaf $W\subseteq(f_*\omega_{X/Y}^{\otimes\nu})^{\vee\vee}$. Throughout the construction, we work over a big open subset $Y^\circ\subseteq Y$, which we may shrink further by removing closed subsets of codimension at least two in $Y$. This does not affect our degree computations, since the determinant of a torsion-free sheaf, and hence its degree, is determined by its restriction to $Y^\circ$. To simplify notation, we suppress restrictions to $Y^\circ$.

\medskip
\noindent\emph{Reduction to a line bundle.}
Let $r \define \mathrm{rank}(W)$ and write $L \define \det W$. On the open subset where $W$ and $f_*\omega_{X/Y}^{\otimes\nu}$ are locally free, antisymmetrization gives an inclusion
\[
    L=\bigwedge^r W\hookrightarrow W^{\otimes r}
    \hookrightarrow (f_*\omega_{X/Y}^{\otimes\nu})^{\otimes r}.
\]
Taking the $\nu$-th tensor power of this inclusion and extending reflexively, we obtain
\[
    L^{\otimes\nu}\hookrightarrow
    \left((f_*\omega_{X/Y}^{\otimes\nu})^{\otimes r\nu}\right)^{\vee\vee}.
\]
Let $g:Z\rightarrow Y$ be the morphism induced by a log resolution of the main component of the $r\nu$-fold fiber product of $X$ over $Y$, chosen to be an isomorphism over the smooth locus of $f$ (as in the setup of Corollary~1.4 of \cite{Park_Logarithmic_base_change}). Set
\[
    N\define nr\nu,\qquad
    \Delta_Z\define(g^{-1}S)_{\mathrm{red}},\qquad \omega_{Z/Y}(\log \Delta_Z) \define \omega_Z(\Delta_Z)\otimes g^*\omega_Y(S)^{-1}.
\]
Here $N$ is the relative dimension of $g$. By semistability, we have
$$\omega_{X/Y}(\log\Delta)
\cong \omega_{X/Y}(\Delta-f^*S)
\cong \omega_{X/Y}$$
over $Y^\circ$. After possibly shrinking $Y^\circ$, the restrictions of $(X,\Delta)$ and $(Y,S)$ over $Y^\circ$ are log smooth pairs. Applying Corollary~1.4 of \cite{Park_Logarithmic_base_change} over $Y^\circ$, we obtain
\begin{equation}
    \label{equation_arakelov_fiber_product_line}
    L^{\otimes\nu}\hookrightarrow(g_* \omega_{Z/Y}(\log \Delta_Z)^{\otimes\nu})^{\vee\vee}.
\end{equation}
Shrinking $Y^\circ$ further if necessary, we may assume that the direct image agrees with its reflexive hull over $Y^\circ$. By adjunction, \eqref{equation_arakelov_fiber_product_line} provides a nonzero section
\begin{equation}
    \label{equation_section}
    s\in H^0\bigl(g^{-1}(Y^\circ), A^{\otimes\nu}\bigr),
    \qquad A \define \omega_{Z/Y}(\log \Delta_Z) \otimes g^*L^{-1}.
\end{equation}
This gives an alternative to the reduction in Section~3.1 of \cite{LYZ}. The line bundle $L$ and the weight of the Hodge structure are related to the original data by $\deg(L)=r\mu(W)$ and $N=nr\nu$.

\medskip
\noindent\emph{The deformation Higgs sheaf.}
We describe the construction for $g$. After possibly shrinking $Y^\circ$ further, we may assume that $S$ is smooth and that the components of $\Delta_Z$, as well as all their intersections, are smooth over the corresponding components of $S$. In particular, the logarithmic cotangent sequence
\begin{equation}
    \label{equation_arakelov_log_cotangent}
    0 \rightarrow g^*\Omega_Y^1(\log S)
    \rightarrow \Omega_Z^1(\log\Delta_Z)
    \rightarrow \Omega_{Z/Y}^1(\log\Delta_Z)
    \rightarrow 0
\end{equation}
is a short exact sequence of locally free sheaves. We write $T_{Z/Y}(-\log\Delta_Z)$ for the dual of the relative logarithmic cotangent sheaf.

For $p\geq1$, we filter $\Omega_Z^p(\log\Delta_Z)$ by the number of differentials coming from the base. Explicitly, let
\[
    \mathrm{Fil}_g^i\Omega_Z^p(\log\Delta_Z) \define \mathrm{im}\left(
       g^*\Omega_Y^i(\log S)\otimes\Omega_Z^{p-i}(\log\Delta_Z)
       \xrightarrow{\wedge} \Omega_Z^p(\log\Delta_Z)
    \right)
\]
for $0\leq i\leq p$, and set $\mathrm{Fil}_g^i=0$ for $i>p$. The first two graded pieces of this filtration yield the short exact sequence
\begin{equation}
    \label{equation_arakelov_two_step}
    0 \rightarrow g^*\Omega_Y^1(\log S) \otimes \Omega_{Z/Y}^{p-1}(\log\Delta_Z) \rightarrow \Omega_Z^p(\log\Delta_Z)/\mathrm{Fil}_g^2 \rightarrow \Omega_{Z/Y}^p(\log\Delta_Z) \rightarrow 0.
\end{equation}
When $m=1$, the term $\mathrm{Fil}_g^2$ vanishes. Over a higher-dimensional base, quotienting by this term removes the forms containing at least two differentials from the base.

For $p+q=N$, set
\[
    \mathcal F^{p,q}
    \define R^qg_*\left(\Omega_{Z/Y}^p(\log\Delta_Z) \otimes \omega_{Z/Y}(\log \Delta_Z)^{-1}\right)/\mathrm{torsion}.
\]
In particular, $\mathcal F^{N,0}=g_*\mathcal O_Z=\mathcal O_Y$.

Tensoring \eqref{equation_arakelov_two_step} with $\omega_{Z/Y}(\log \Delta_Z)^{-1}$, taking the connecting homomorphism from $R^qg_*$ to $R^{q+1}g_*$, and applying the projection formula, we obtain, after passing to the torsion-free quotients, the map
\[
    \tau^{p,q}:\mathcal F^{p,q}\longrightarrow
    \mathcal F^{p-1,q+1}\otimes\Omega_Y^1(\log S).
\]
Note that
\[
    \Omega_{Z/Y}^p(\log\Delta_Z) \otimes \omega_{Z/Y}(\log \Delta_Z)^{-1} \cong \bigwedge^q T_{Z/Y}(-\log\Delta_Z).
\]
Under this identification, contraction of $\tau^{N,0}(1)$ with a logarithmic tangent vector $w$ gives the image of the Kodaira--Spencer class $\KS_g(w)$ in $\mathcal F^{N-1,1}$. Equivalently, $\KS_g$ is the connecting map obtained by dualizing \eqref{equation_arakelov_log_cotangent} and applying $g_*$.

On a general smooth fiber $Z_y$, contraction of $\tau^{p,q}$ with a tangent vector $w \in T_yY$ is given by the composite
\begin{equation}
    \label{equation_cup_product_description_tau}
    H^q(Z_y,\textstyle\bigwedge^q T_{Z_y})
    \xrightarrow{\ \KS_g(w)\smile(-)\ }
    H^{q+1}(Z_y,T_{Z_y}\otimes\textstyle\bigwedge^q T_{Z_y})
    \xrightarrow{\ \wedge\ }
    H^{q+1}(Z_y,\textstyle\bigwedge^{q+1}T_{Z_y}).
\end{equation}
These operations commute: interchanging two Kodaira--Spencer classes introduces a minus sign in the cohomological cup product and a second minus sign in the exterior product of tangent vectors. It follows that $\tau\wedge\tau=0$ on the smooth locus and hence everywhere on $Y^\circ$, since the target is torsion-free. The pair
\[
    (\mathcal F,\tau)\define
    \left(\bigoplus_{p+q=N}\mathcal F^{p,q},
          \bigoplus_{p+q=N}\tau^{p,q}\right)
\]
is the deformation Higgs sheaf of $g$ constructed by Viehweg and Zuo. For further details on this construction, we refer the reader to Section~4 of \cite{VZ_Base_spaces} and Section~2.2 of \cite{LYZ}.

\medskip
\noindent\emph{The cyclic cover and its system of Hodge bundles.}
Taking the $\nu$-th root of the nonzero section $s$ in \eqref{equation_section} defines a cyclic cover. For the details of this construction, we refer the reader to Construction~3.5 and Corollary~3.11 of \cite{Esnault_Viehweg_Vanishing}. Endow
$$\mathcal{A} \define \bigoplus_{i=0}^{\nu-1} A^{-i}$$
with the algebra structure in which multiplication of elements whose degrees add up to at least $\nu$ uses $s^\vee: A^{-\nu} \rightarrow \mathcal O_Z$. Let $\pi:\widehat Z\rightarrow Z$ be the normalization of the cover
$$\underline{\mathrm{Spec}}_Z\left(\mathcal{A}\right) \rightarrow Z.$$
Let $U \subseteq Z$ be an open subset over which $A$ is trivial, and fix a local frame $e$ of $A|_U$. Writing $s|_U = a e^{\otimes \nu}$ for some $a \in H^0(U,\mathcal{O}_U)$, the algebra defining the cyclic cover restricts to
$$\left.\bigoplus_{i=0}^{\nu-1} A^{-i}\right|_U \cong \mathcal{O}_U[t]/(t^\nu-a),$$
where $t$ corresponds to the local generator $e^{-1}$ of $A^{-1}|_U$. Thus, before normalization, the cyclic cover is locally given by
$$\underline{\mathrm{Spec}}_U\left(\mathcal{O}_U[t]/(t^\nu-a)\right).$$
Pulling back to the normalization, the section $t\pi^*e$ of $\pi^*A$ satisfies
$$(t\pi^*e)^{\otimes\nu} = \pi^*s.$$
These local sections glue to a global section of $\pi^*A$, called the tautological root of $\pi^*s$.

The cyclic group of order $\nu$ acts on $\widehat Z$ and on $\pi_*\mathcal O_{\widehat Z}$, giving rise to the eigensheaf decomposition
\[
    \pi_*\mathcal O_{\widehat Z}
    =\bigoplus_{i=0}^{\nu-1}
       A^{-i}\otimes
       \mathcal O_Z\left(\left\lfloor\frac{i}{\nu}D\right\rfloor\right),
\]
where $D = \mathrm{div}(s)$. The round-down is taken coefficientwise and accounts for the multiplicities of the components of $D$. In our setting, $D$ may be singular even on the general fiber.

Choose a resolution of the normalized cover, denote the composite morphism by $\psi:\widetilde Z\rightarrow Z$, and set
$$h\define g\circ\psi, \qquad S_h\define S+T,$$
where $T$ is the reduced divisor formed by the additional divisorial components of the discriminant of $h$. After shrinking $Y^\circ$ in codimension at least two and resolving the inverse image of the boundary, we may assume that $h$ is smooth over $Y^\circ\setminus S_h$, that $S_h$ is smooth on $Y^\circ$, and that
$$\Pi\define(h^{-1}S_h)_{\mathrm{red}}$$
is a simple normal crossing divisor whose strata are smooth over the corresponding boundary components. We can thus form the logarithmic relative differentials of $h$ and, as in \eqref{equation_arakelov_two_step}, obtain the short exact sequences
\begin{equation}
    \label{equation_arakelov_two_step_h}
    0 \rightarrow h^*\Omega_Y^1(\log S_h)\otimes\Omega_{\widetilde Z/Y}^{p-1}(\log \Pi) \rightarrow \Omega_{\widetilde Z}^p(\log \Pi)/\mathrm{Fil}_h^2 \rightarrow \Omega_{\widetilde Z/Y}^p(\log \Pi) \rightarrow 0.
\end{equation}

Over $Y^\circ\setminus S_h$, the local system $R^Nh_*\mathbb C$ underlies a polarized variation of Hodge structure. The Hodge decomposition over a point $y$ of this open subset is given by
\[
    H^N(\widetilde Z_y,\mathbb C)
      =\bigoplus_{p+q=N} H^q(\widetilde Z_y,\Omega_{\widetilde Z_y}^p).
\]
For $p+q=N$, set
$$\mathcal{E}^{p,q} \define R^qh_*\Omega_{\widetilde Z/Y}^p(\log\Pi).$$
The connecting homomorphisms associated with the short exact sequences \eqref{equation_arakelov_two_step_h}, together with the projection formula, yield maps
$$\theta^{p,q}:\mathcal{E}^{p,q} \rightarrow \mathcal{E}^{p-1,q+1}\otimes\Omega_Y^1(\log S_h).$$
Together, these sheaves and maps define the graded Higgs bundle
$$(\mathcal{E},\theta) \define \left(\bigoplus_{p+q=N}\mathcal{E}^{p,q},\bigoplus_{p+q=N}\theta^{p,q}\right).$$
By Proposition~2.1 of \cite{LYZ}, this is the system of Hodge bundles associated with Deligne's quasi-canonical extension of the polarized variation of Hodge structure on the middle cohomology of the smooth part of $h$.

\medskip
\noindent\emph{The comparison morphism.}
We construct maps
\[
    \rho^{p,q}:L\otimes\mathcal F^{p,q}\rightarrow\mathcal E^{p,q}.
\]
For details of the construction, we refer the reader to Lemma~4.4 of \cite{VZ_Base_spaces} and Proposition~2.4 of \cite{LYZ}. The tautological root on the cyclic cover pulls back to a section of $\psi^*A$ and hence yields a morphism $\psi^*A^{-1}\hookrightarrow\mathcal O_{\widetilde Z}$. Pullback of logarithmic forms also gives a morphism $$\psi^*\Omega_Z^p(\log\Delta_Z)\rightarrow \Omega_{\widetilde Z}^p(\log\Pi)$$ since $\psi^{-1}(\Delta_Z)\subseteq\Pi$ set-theoretically. This morphism preserves the filtrations by base differentials via the natural inclusion
\[
    \iota:\Omega_Y^1(\log S)\hookrightarrow\Omega_Y^1(\log S_h).
\]
Consequently, pulling back forms and then multiplying by the tautological root yields a morphism of short exact sequences:
\[
\resizebox{\textwidth}{!}{%
\begin{tikzcd}[ampersand replacement=\&, column sep=small]
    0 \& {\psi^*\left(g^*\Omega_Y^1(\log S) \otimes \Omega_{Z/Y}^{p-1}(\log\Delta_Z) \otimes A^{-1}\right)} \& {\psi^*\left((\Omega_Z^p(\log\Delta_Z)/\mathrm{Fil}_g^2) \otimes A^{-1}\right)} \& {\psi^*\left(\Omega_{Z/Y}^p(\log\Delta_Z) \otimes A^{-1}\right)} \& 0 \\
    0 \& {h^*\Omega_Y^1(\log S_h)\otimes\Omega_{\widetilde Z/Y}^{p-1}(\log \Pi)} \& {\Omega_{\widetilde Z}^p(\log \Pi)/\mathrm{Fil}_h^2} \& {\Omega_{\widetilde Z/Y}^p(\log \Pi)} \& 0
    \arrow[from=1-1, to=1-2]
    \arrow[from=1-2, to=1-3]
    \arrow[from=1-2, to=2-2]
    \arrow[from=1-3, to=1-4]
    \arrow[from=1-3, to=2-3]
    \arrow[from=1-4, to=1-5]
    \arrow[from=1-4, to=2-4]
    \arrow[from=2-1, to=2-2]
    \arrow[from=2-2, to=2-3]
    \arrow[from=2-3, to=2-4]
    \arrow[from=2-4, to=2-5]
\end{tikzcd}%
}
\]
By adjunction, the morphism
$$\psi^*\left(\Omega_{Z/Y}^p(\log\Delta_Z) \otimes A^{-1}\right) \rightarrow \Omega_{\widetilde Z/Y}^p(\log \Pi)$$
induces the maps
$$R^qg_*\left(\Omega_{Z/Y}^p(\log\Delta_Z) \otimes A^{-1}\right) \rightarrow R^qh_*\psi^*\left(\Omega_{Z/Y}^p(\log\Delta_Z) \otimes A^{-1}\right) \rightarrow R^qh_*\Omega_{\widetilde Z/Y}^p(\log\Pi) = \mathcal E^{p,q}.$$
Since $A^{-1}=\omega_{Z/Y}(\log \Delta_Z)^{-1}\otimes g^*L$, the projection formula identifies the torsion-free quotient of the source with $L\otimes\mathcal F^{p,q}$. Since the target is locally free, the composite factors through this quotient and defines the comparison morphism $\rho^{p,q}$.

Naturality of the connecting homomorphisms gives the commutative diagram
\begin{equation}
    \label{equation_arakelov_comparison}
    \begin{tikzcd}[column sep=large]
        {L \otimes \mathcal F^{p,q}} & {L \otimes \mathcal F^{p-1,q+1}\otimes\Omega_Y^1(\log S)} \\
        {\mathcal E^{p,q}} & {\mathcal E^{p-1,q+1}\otimes\Omega_Y^1(\log S_h).}
        \arrow["{\mathrm{id}_L \otimes \tau^{p,q}}", from=1-1, to=1-2]
        \arrow["{\rho^{p,q}}"', from=1-1, to=2-1]
        \arrow["{\rho^{p-1,q+1}\otimes\iota}", from=1-2, to=2-2]
        \arrow["{\theta^{p,q}}"', from=2-1, to=2-2]
    \end{tikzcd}
\end{equation}
In bidegree $(N,0)$, the source is $L$, and $\rho^{N,0}:L\hookrightarrow\mathcal E^{N,0}$ is injective.

The ambient Higgs field $\theta$ takes values in $\mathcal E \otimes \Omega_Y^1(\log S_h)$, whereas its restriction to the comparison image $\rho(L \otimes \mathcal{F})$ factors through $\Omega_Y^1(\log S)$. We can therefore use $T_Y(-\log S)$ to generate the successive graded pieces from $L$.

\medskip
\noindent\emph{The Higgs subsheaf generated by $L$.}
For $0\leq q\leq N$, we contract the $q$-fold iterate of $\mathrm{id}_L \otimes \tau$ with logarithmic tangent vectors and apply the comparison morphism. Since the contractions commute, we obtain a map
\[
    L\otimes\mathrm{Sym}^q T_Y(-\log S)
    \rightarrow L \otimes \mathcal{F}^{N-q,q}
    \xrightarrow{\ \rho^{N-q,q}\ }\mathcal E^{N-q,q}.
\]
Let $H^q$ denote its image and let $\ell$ be the largest index for which $H^\ell\neq0$. Then $H^0\cong L$ and $\ell\leq N$. By \eqref{equation_arakelov_comparison}, $H=\bigoplus_{q=0}^\ell H^q$ is a Higgs subsheaf of $(\mathcal E,\theta)$, and by construction we have surjections
\begin{equation}
    \label{equation_arakelov_higgs_quotients}
    L\otimes\mathrm{Sym}^q T_Y(-\log S)\twoheadrightarrow H^q.
\end{equation}

We first show that $\deg(H) \leq 0$. Let $M$ be an ample divisor on $Y$ and choose a smooth complete intersection curve $C$ cut out by $m-1$ general members of $|dM|$ for some sufficiently large integer $d > 0$ (if $m=1$, we take $C=Y$). Since $\mathrm{codim}(Y \setminus Y^\circ) \geq 2$, we may assume that $C \subseteq Y^\circ$ and that $C$ meets $S_h$ transversely. The polarized variation of Hodge structure on $Y^\circ \setminus S_h$ restricts to a polarized variation of Hodge structure on $C \setminus (C \cap S_h)$. By Simpson's theory of Higgs bundles on noncompact curves (see \cite{Simpson_Harmonic_Bundles}), the associated system of Hodge bundles, endowed with its natural parabolic structure, is polystable of parabolic degree zero. Endowing the saturation of $H|_C$ in $\mathcal{E}|_C$ with the induced parabolic structure, we deduce that its parabolic degree is nonpositive. Since the parabolic weights are nonnegative, its ordinary degree is nonpositive as well. Thus,
$$0 \geq \deg(H|_C) = d^{m-1}c_1(H).M^{m-1}.$$
Consequently, $H$ has nonpositive degree with respect to every ample polarization on $Y$. Since $K_Y+S$ is nef, we conclude by continuity of the intersection product that
$$\deg(H) = c_1(H).(K_Y+S)^{m-1} \leq 0.$$

Since $Y$ is smooth, $S$ is a reduced simple normal crossing divisor, and $K_Y+S$ is nef and big, Theorem~C of \cite{Guenancia_Taji_Orbifold} implies that $T_Y(-\log S)$ is semistable with respect to $K_Y+S$. Its dual $\Omega_Y^1(\log S)$ is semistable as well. Since $(K_Y+S)^{m-1}$ is a movable curve class in the sense of Definition~2.1 of \cite{GKP_Movable_curves}, Corollary~4.3 of loc. cit. implies that their symmetric powers are also semistable. Set
\[
    \mu_\Omega\define\mu(\Omega_Y^1(\log S))=\frac{(K_Y+S)^m}{m}, \qquad x_q\define\mathrm{rank}(H^q).
\]
By \eqref{equation_arakelov_higgs_quotients}, each nonzero $H^q$ is a torsion-free quotient of a semistable sheaf of slope $\deg(L)-q\mu_\Omega$. Hence
\[
    0\geq\deg(H)=\sum_{q=0}^\ell\deg(H^q)
    \geq\sum_{q=0}^\ell x_q\bigl(\deg(L)-q\mu_\Omega\bigr),
\]
and consequently
\begin{equation}
    \label{equation_arakelov_weighted_degree}
    \deg(L)\leq
       \frac{\sum_{q=0}^\ell qx_q}{\sum_{q=0}^\ell x_q}\,\mu_\Omega.
\end{equation}

\medskip
\noindent\emph{The Kodaira--Spencer rank and Hilbert functions.}
Let $\eta$ be the generic point of $Y$ and choose a generator $a$ of $L_\eta$. The generic fiber of $g$ is the $r\nu$-fold product of the generic fiber of $f$. If $p_i$ denotes the $i$-th projection, then, under the product decomposition of the tangent bundle, we have
\[
    \KS_{g,\eta}(w)=\sum_{i=1}^{r\nu}p_i^*\KS_{f,\eta}(w),
\]
for every tangent vector $w \in T_{Y,\eta}$. Indeed, the first-order deformation of the product in direction $w$ is obtained by taking the product of the first-order deformations of its factors. In local trivializations, the first-order changes of coordinates act separately on each factor, so the tangent cocycle has components $p_i^*\KS_{f,\eta}(w)$. Thus $\KS_{g,\eta}(w)=0$ whenever $w\in\ker(\KS_{f,\eta})$. By the cup-product description \eqref{equation_cup_product_description_tau} of $\tau$, such a $w$ annihilates the generator of $\mathcal F^{N,0}_\eta$. By \eqref{equation_arakelov_comparison}, contraction of $\theta$ with $w$ therefore annihilates the image of $a$ in $\mathcal E^{N,0}_\eta$. Since the contraction operators commute, the same holds for all of $H_\eta$.

Choose lifts to $T_{Y,\eta}$ of a basis of $T_{Y,\eta}/\ker(\KS_{f,\eta})$ and denote the corresponding contractions on $H_\eta$ by $\theta_1,\ldots,\theta_k$. Since $H_\eta$ is generated by $a$, we obtain a surjection of graded $\mathbb{C}(Y)[t_1,\ldots,t_k]$-modules
\[
    \mathbb{C}(Y)[t_1,\ldots,t_k]\twoheadrightarrow H_\eta,\qquad
    P\mapsto P(\theta_1,\ldots,\theta_k)a.
\]
In particular, $q\mapsto x_q$ is the Hilbert function of a graded module generated in degree zero. If $k=0$, then $\ell=0$ and \eqref{equation_arakelov_weighted_degree} gives $\deg(L)\leq0$. Suppose that $k>0$. By Theorem~2.1 of \cite{Boij_Smith_Hilbert}, the ranks of the graded pieces of $H$ satisfy
\[
    (q+1)x_{q+1}\leq(q+k)x_q
\]
for all $0 \leq q < \ell$. Multiplying these inequalities by $\ell-q$ and summing over $q$, we obtain
\begin{align*}
    0
    &\leq\sum_{q=0}^{\ell-1}(\ell-q)
             \bigl((q+k)x_q-(q+1)x_{q+1}\bigr)\\
    &=k\ell\sum_{q=0}^\ell x_q-(k+1)\sum_{q=0}^\ell qx_q.
\end{align*}
It follows that
\[
    \frac{\sum_{q=0}^\ell qx_q}{\sum_{q=0}^\ell x_q}
    \leq\frac{\ell k}{k+1}.
\]
Substituting this bound into \eqref{equation_arakelov_weighted_degree} and using $\ell\leq N=nr\nu$ as well as $\mu_\Omega > 0$, we obtain in all cases
\[
    r\mu(W)=\deg(L)\leq
       \frac{n \cdot r \cdot \nu \cdot k}{m \cdot (k+1)} \cdot (K_Y+S)^m.
\]
Dividing by $r$ gives the claimed inequality.
\end{proof}

\section{Applications of the Arakelov inequality}
\label{section_applications}

\subsection{An upper bound on the volume of the relative canonical divisor}
\label{subsection_volume_relative_canonical}

A version of Corollary \ref{corollary_volume_relative_canonical} is established in Theorem~2 of \cite{LTZ}. In addition to weakening some of their assumptions, we provide a different proof and obtain an explicit expression for the coefficient appearing in the inequality. In contrast, the authors of loc. cit. establish the existence of a constant depending on $m$, $n$, and an auxiliary integer $\ell$, without computing it explicitly. Our coefficient is independent of $\ell$ and incorporates the generic rank $\rank(\KS_f)$ of the logarithmic Kodaira--Spencer map. The main ingredient in our proof is the Arakelov inequality established in Theorem \ref{theorem_arakelov_inequality}.

\begin{proof}[Proof of Corollary \ref{corollary_volume_relative_canonical}]
If $\mathrm{vol}(\omega_{X/Y}) = 0$, there is nothing to prove. We may therefore assume that $\mathrm{vol}(\omega_{X/Y}) > 0$, or equivalently, that $K_{X/Y}$ is big. Fix $\epsilon > 0$. By Fujita's approximation theorem (see Theorem~3.1 of \cite{Ein_Fujita_approximation}), there exists a birational morphism $\mu:X' \rightarrow X$ from a smooth projective variety $X'$ and a decomposition $$\mu^*K_{X/Y} \sim_{\mathbb{Q}} A+E,$$ where $A$ is an ample $\mathbb{Q}$-divisor and $E$ is an effective $\mathbb{Q}$-divisor such that $$A^{n+m} \geq \mathrm{vol}(\omega_{X/Y})-\epsilon.$$

Set $h \define f \circ \mu:X' \rightarrow Y$ and choose a general closed point $y \in Y$ such that the fibers $F' \define h^{-1}(y)$ and $F \define f^{-1}(y)$ are smooth and the restriction $\mu|_{F'}:F' \rightarrow F$ is birational. For every sufficiently large and divisible integer $\nu > 0$, the divisors $\nu A$ and $\nu E$ are integral and we have
$$\nu\mu^*K_{X/Y} \sim \nu A+\nu E.$$

Since $E$ is effective, there is an injection $$\mathcal{O}_{X'}(\nu A) \hookrightarrow \mathcal{O}_{X'}(\nu A+\nu E) \cong \mu^*\omega_{X/Y}^{\otimes \nu}.$$
Applying the projection formula, we obtain 
\begin{equation}
    \label{equation_injection_proof_volume}
    h_*\mathcal{O}_{X'}(\nu A) \hookrightarrow h_*\mu^*\omega_{X/Y}^{\otimes \nu} \cong f_*\omega_{X/Y}^{\otimes \nu},
\end{equation} where the last isomorphism follows from the fact that $\mu_*\mathcal{O}_{X'} \cong \mathcal{O}_X$ since $\mu$ is a proper birational morphism and $X$ is normal.

Since $A|_{F'}$ is ample and $\nu$ is sufficiently large and divisible, the sheaf $h_*\mathcal{O}_{X'}(\nu A)$ is nonzero. Moreover, by \eqref{equation_injection_proof_volume}, it is a torsion-free coherent subsheaf of $f_*\omega_{X/Y}^{\otimes \nu}$. Consequently, Theorem \ref{theorem_arakelov_inequality} yields 
\begin{equation}
    \label{equation_inequality_proof_volume}
    \frac{c_1(h_*\mathcal{O}_{X'}(\nu A)).(K_Y+S)^{m-1}}{\mathrm{rank}(h_*\mathcal{O}_{X'}(\nu A))} \leq \frac{n \cdot \nu \cdot \rank(\KS_f)}{m \cdot (\rank(\KS_f)+1)} \cdot (K_Y+S)^m.
\end{equation}

By ampleness of $A$, relative Serre vanishing yields $R^ih_*\mathcal{O}_{X'}(\nu A) = 0$ for every $i > 0$ and every sufficiently large and divisible integer $\nu$. In this setting, the Grothendieck--Riemann--Roch theorem (see Theorem~15.2 of \cite{Fulton_Intersection_Theory}) takes the form
\begin{equation}
    \label{equation_GRR}
    \mathrm{ch}\left(h_*\mathcal{O}_{X'}(\nu A)\right).\mathrm{td}(T_Y)
    = h_*\left(e^{\nu A}.\mathrm{td}(T_{X'})\right).
\end{equation}
Comparing the codimension-zero components on both sides of \eqref{equation_GRR}, we see that the highest power of $\nu$ contributing to the rank of $h_*\mathcal{O}_{X'}(\nu A)$ arises from the term
$$\frac{\nu^n}{n!}h_*(A^n).$$
Since $h_*(A^n) = (A|_{F'})^n[Y]$, we obtain
$$\mathrm{rank}(h_*\mathcal{O}_{X'}(\nu A)) = \frac{\nu^n}{n!}(A|_{F'})^n + O(\nu^{n-1}).$$

Similarly, comparing the codimension-one components on both sides of \eqref{equation_GRR}, we observe that the highest power of $\nu$ contributing to the first Chern class of $h_*\mathcal{O}_{X'}(\nu A)$ arises from the term
$$\frac{\nu^{n+1}}{(n+1)!}h_*(A^{n+1}).$$
Consequently, we have
$$c_1(h_*\mathcal{O}_{X'}(\nu A)) = \frac{\nu^{n+1}}{(n+1)!}h_*(A^{n+1}) + O(\nu^n).$$ Combining the above computations of the rank and the first Chern class of $h_*\mathcal{O}_{X'}(\nu A)$ with \eqref{equation_inequality_proof_volume}, multiplying both sides by the rank, dividing by $\nu^{n+1}$, and letting $\nu \rightarrow \infty$ through sufficiently divisible integers, we obtain
\begin{equation}
    \label{equation_inequality_proof_volume_2}
    A^{n+1}.h^*(K_Y+S)^{m-1} \leq \frac{n \cdot (n+1) \cdot \rank(\KS_f)}{m \cdot (\rank(\KS_f)+1)} \cdot A^n.h^*(K_Y+S)^m,
\end{equation}
where we have applied the projection formula on both sides of the inequality.

Since $A$ is ample and $h^*(K_Y+S)$ is nef, Corollary~1.6.3 of \cite{Lazarsfeld_Positivity_I} yields
\begin{equation}
    \label{equation_inequality_Lazarsfeld}
    A^{n+m}\Big(A^n.h^*(K_Y+S)^m\Big)^{m-1} \leq \Big(A^{n+1}.h^*(K_Y+S)^{m-1}\Big)^m.
\end{equation}
Note that
$$A^n.h^*(K_Y+S)^m = (A|_{F'})^n \cdot (K_Y+S)^m > 0,$$
since $A|_{F'}$ is ample and $K_Y+S$ is nef and big. Thus,
\begin{align*}
    A^{n+m} &\leq \frac{\Big(A^{n+1}.h^*(K_Y+S)^{m-1}\Big)^m}{\Big(A^n.h^*(K_Y+S)^m\Big)^{m-1}} \\
    &\leq \left(\frac{n \cdot (n+1) \cdot \rank(\KS_f)}{m \cdot (\rank(\KS_f)+1)}\right)^m \cdot A^n.h^*(K_Y+S)^m,
\end{align*}
where we have used \eqref{equation_inequality_Lazarsfeld} in the first inequality and \eqref{equation_inequality_proof_volume_2} in the second one.

To conclude, we relate $(A|_{F'})^n$ to $\mathrm{vol}(\omega_F)$. Since $F'$ is a general fiber, it is not contained in the support of the effective divisor $E$. Hence, $E|_{F'}$ is effective. Restricting the decomposition of $\mu^*K_{X/Y}$ to $F'$, we obtain
$$(\mu^*K_{X/Y})|_{F'} \sim_{\mathbb{Q}} A|_{F'} + E|_{F'}.$$
Moreover, by adjunction, we have
$$(\mu^*K_{X/Y})|_{F'} \sim (\mu|_{F'})^*K_F.$$
For every sufficiently large and divisible integer $\nu$, we thus obtain an injection
$$H^0(F',\mathcal{O}_{F'}(\nu A|_{F'})) \hookrightarrow H^0(F',\mathcal{O}_{F'}(\nu(\mu|_{F'})^*K_F)) \cong H^0(F,\omega_F^{\otimes \nu}),$$
where the last isomorphism follows from the projection formula. Consequently,
$$(A|_{F'})^n = \mathrm{vol}(A|_{F'}) \leq \mathrm{vol}(\omega_F).$$ Combining the preceding inequalities, we obtain
\begin{align*}
    \mathrm{vol}(\omega_{X/Y})-\epsilon
    &\leq A^{n+m} \\
    &\leq \left(\frac{n \cdot (n+1) \cdot \rank(\KS_f)}{m \cdot (\rank(\KS_f)+1)}\right)^m \cdot \mathrm{vol}(\omega_F) \cdot (K_Y+S)^m.
\end{align*}
Since $\epsilon > 0$ was arbitrary, this completes the proof.
\end{proof}

\subsection{Inequalities for the CM line bundle}
\label{subsection_CM_line_bundle}

Throughout this subsection, we work with semistable families of canonically polarized varieties, that is, flat families $f:X \rightarrow Y$ for which the relative canonical divisor $K_{X/Y}$ is relatively ample. In this setting, the generic rank of the logarithmic Kodaira--Spencer map coincides with the variation of the family.

Recall that the first Chern class of the CM line bundle $\lambda_\mathrm{CM}$ associated with a family $f:X \rightarrow Y$ of canonically polarized varieties of dimension $n$ is given by
$$c_1(\lambda_{\mathrm{CM}}) = f_*(K_{X/Y}^{n+1})$$
(see Section~2.3 of \cite{Patakfalvi_Xu_CM}). We can use the Arakelov inequality established in Theorem \ref{theorem_arakelov_inequality} to bound the degree of $\lambda_{\mathrm{CM}}$ as follows.

\begin{proof}[Proof of Corollary \ref{corollary_degree_CM_line_bundle}]
    Applying Theorem \ref{theorem_arakelov_inequality} to $W = f_*\omega_{X/Y}^{\otimes \nu}$, we obtain
    \begin{equation}
        \label{equation_inequality_CM}
        \frac{c_1(f_*\omega_{X/Y}^{\otimes \nu}).(K_Y+S)^{m-1}}{\mathrm{rank}(f_*\omega_{X/Y}^{\otimes \nu})} \leq \frac{n \cdot \nu \cdot \mathrm{var}(f)}{m \cdot (\mathrm{var}(f)+1)} \cdot (K_Y+S)^m.
    \end{equation}
    Since $K_F$ is ample, Serre vanishing combined with asymptotic Riemann--Roch (see Theorem~1.1.24 of \cite{Lazarsfeld_Positivity_I}) yields, for every sufficiently large integer $\nu$,
    $$\mathrm{rank}(f_*\omega_{X/Y}^{\otimes \nu}) = h^0(F,\nu K_F) = \frac{\nu^n}{n!}\mathrm{vol}(\omega_F) + O(\nu^{n-1}),$$
    where $F$ denotes the general fiber of $f$. Furthermore, by relative ampleness of $K_{X/Y}$, we have $R^if_*\omega_{X/Y}^{\otimes \nu} = 0$ for every $i > 0$ and every sufficiently large integer $\nu$. A Grothendieck--Riemann--Roch computation analogous to the one in Subsection \ref{subsection_volume_relative_canonical} then gives
    $$c_1(f_*\omega_{X/Y}^{\otimes \nu}) = \frac{\nu^{n+1}}{(n+1)!}f_*(K_{X/Y}^{n+1}) + O(\nu^n).$$

    Combining the above computations of the rank and the first Chern class of $f_*\omega_{X/Y}^{\otimes \nu}$ with \eqref{equation_inequality_CM}, multiplying both sides by the rank, dividing by $\nu^{n+1}$, and letting $\nu \rightarrow \infty$, we obtain $$\deg(\lambda_{\mathrm{CM}}) = c_1(\lambda_{\mathrm{CM}}).(K_Y+S)^{m-1} \leq \frac{n \cdot (n+1) \cdot \mathrm{var}(f)}{m \cdot (\mathrm{var}(f)+1)} \cdot \mathrm{vol}(\omega_F) \cdot (K_Y+S)^m,$$
    as desired.
\end{proof}

Assuming in addition that $\lambda_{\mathrm{CM}}$ is nef, we can extend the preceding bound to all mixed intersection numbers of $c_1(\lambda_{\mathrm{CM}})$ and $K_Y+S$, thereby obtaining an upper bound on the volume of the CM line bundle.

\begin{proof}[Proof of Corollary \ref{corollary_volume_CM_line_bundle}]
    Since both $\lambda_{\mathrm{CM}}$ and $K_Y+S$ are nef, Corollary~1.6.3 of \cite{Lazarsfeld_Positivity_I} yields
    $$c_1(\lambda_{\mathrm{CM}})^j.(K_Y+S)^{m-j} \leq \frac{\Big(c_1(\lambda_{\mathrm{CM}}).(K_Y+S)^{m-1}\Big)^j}{\Big((K_Y+S)^m\Big)^{j-1}}$$
    for every $1 \leq j \leq m$, where the denominator is positive by nefness and bigness of $K_Y+S$. Combining this inequality with Corollary \ref{corollary_degree_CM_line_bundle}, we obtain
    $$c_1(\lambda_{\mathrm{CM}})^j.(K_Y+S)^{m-j} \leq \left(\frac{n \cdot (n+1) \cdot \mathrm{var}(f)}{m \cdot (\mathrm{var}(f)+1)} \cdot \mathrm{vol}(\omega_F)\right)^j \cdot (K_Y+S)^m$$
    for every $1 \leq j \leq m$.

    Since $\lambda_{\mathrm{CM}}$ is nef, we have $\mathrm{vol}(\lambda_{\mathrm{CM}}) = c_1(\lambda_{\mathrm{CM}})^m$. Taking $j=m$ in the preceding inequality therefore yields the desired upper bound on the volume of the CM line bundle.
\end{proof}

The additional nefness assumption in Corollary \ref{corollary_volume_CM_line_bundle} is natural in view of the positivity properties of the CM line bundle. Indeed, by Theorem~1.1 of \cite{Patakfalvi_Xu_CM}, the CM line bundle is ample on the KSBA moduli space. In particular, nefness is automatic for KSBA-stable families, and the corollary applies to such families whenever the remaining assumptions are satisfied.

\section{The strict Arakelov inequality over a higher-dimensional base}
\label{section_strict_Arakelov}

In \cite{LYZ}, the strict Arakelov inequality is established for families over a smooth projective curve. Assuming that equality holds, the authors first compute the slopes of the kernels of the multiplication maps. After a suitable base change and twist, they apply Corollary~3.10 of \cite{Simpson_Higgs} to obtain an integrable connection that induces connections on the symmetric powers of the resulting vector bundle and preserves the corresponding multiplication kernels. Using local trivializations induced by these connections, they show that the projective models of the fibers defined by $W$ are locally constant up to isomorphism. This implies that the family is birationally isotrivial, yielding a contradiction.

This strategy does not directly extend to higher-dimensional bases, since Simpson's correspondence requires an additional numerical vanishing condition on the second Chern character, which is automatic over a curve but need not hold in higher dimensions. We therefore follow \cite{LYZ} in studying the multiplication maps, but replace the argument relying on Simpson's correspondence with one based on algebraic group actions and semistability.

\begin{proof}[Proof of Theorem \ref{theorem_strict_arakelov_inequality}]
By Theorem \ref{theorem_arakelov_inequality}, it suffices to exclude the case of equality in the Arakelov inequality. We therefore argue by contradiction and assume that
$$\mu(W) = \frac{n \cdot \nu \cdot \rank(\KS_f)}{m \cdot (\rank(\KS_f)+1)} \cdot (K_Y+S)^m \define \mu_0.$$
Let $W'$ be a nonzero torsion-free subsheaf of $W$. Since $W'$ is also a subsheaf of $\left(f_*\omega_{X/Y}^{\otimes \nu}\right)^{\vee\vee}$, Theorem \ref{theorem_arakelov_inequality} implies that
$$\mu(W') \leq \mu_0.$$
Consequently, $W$ is semistable.

\medskip
\noindent\emph{The multiplication maps and their kernels.}
Let $Y^\circ \subseteq Y$ be the big open subset appearing in the statement of the theorem. For every integer $d > 0$, multiplication of relative pluricanonical sections yields a map
$$\mathrm{Sym}^{d}\left(W|_{Y^\circ}\right) \rightarrow \left(f_*\omega_{X/Y}^{\otimes d\nu}\right)|_{Y^\circ}.$$
Composing with the natural inclusion into the restriction of the reflexive hull and extending across $Y \setminus Y^\circ$ by reflexivity, we obtain the $d$-fold multiplication map
$$m_d: \mathrm{Sym}^{[d]}\left( W \right) \rightarrow \left( f_* \omega_{X/Y}^{\otimes d\nu} \right)^{\vee \vee}.$$
Setting $K_{m_d} \define \ker(m_d)$ and $I_{m_d} \define \mathrm{im}(m_d)$, note that $I_{m_d} \neq 0$, since the general fiber of $f$ is integral and the $d$-th power of a nonzero section of $W$ at the generic point of $Y$ is nonzero. We obtain the short exact sequence
\begin{equation}
    \label{equation_ses_multiplication_map}
    0 \rightarrow K_{m_d} \rightarrow \mathrm{Sym}^{[d]}\left( W \right) \rightarrow I_{m_d} \rightarrow 0.
\end{equation}
Since $(K_Y+S)^{m-1}$ is a movable curve class in the sense of Definition 2.1 of \cite{GKP_Movable_curves}, Corollary 4.3 of loc. cit. implies that $\mathrm{Sym}^{[d]}\left( W \right)$ is semistable of slope $d\mu_0$.

Applying Theorem \ref{theorem_arakelov_inequality} directly to $I_{m_d}$, we obtain
$$\mu(I_{m_d}) \leq d\mu_0.$$
On the other hand, combining the short exact sequence \eqref{equation_ses_multiplication_map} with the semistability of $\mathrm{Sym}^{[d]}\left( W \right)$ yields
$$\mu(I_{m_d}) \geq \mu\left( \mathrm{Sym}^{[d]}\left( W \right) \right) = d\mu_0.$$
Consequently, $\mu(I_{m_d}) = d\mu_0$. If $K_{m_d} \neq 0$, returning to the short exact sequence \eqref{equation_ses_multiplication_map}, we deduce that $\mu(K_{m_d}) = d\mu_0$ and hence that $K_{m_d}$ is a semistable subsheaf of $\mathrm{Sym}^{[d]}\left( W \right)$ of the same slope.

\medskip
\noindent\emph{The projective models of the fibers.}
Up to this point, we have proceeded as in \cite{LYZ}. We now deviate from their argument. Recall that the evaluation map
$$f^*(W|_{Y^\circ}) \rightarrow \omega_{X/Y}^{\otimes \nu}|_{f^{-1}(Y^\circ)}$$
defines a $Y^\circ$-rational map
$$\eta: f^{-1}(Y^\circ) \dashrightarrow \mathbb{P}_{Y^\circ}(W|_{Y^\circ}).$$
Let $X' \subseteq f^{-1}(Y^\circ)$ be the largest open subset on which the evaluation map is surjective, so that $\eta|_{X'}$ is a morphism. Set
$$Z \define \overline{\eta|_{X'}(X')} \subseteq \mathbb{P}_{Y^\circ}(W|_{Y^\circ})$$
and endow it with the reduced scheme structure. The following diagram summarizes the setup:
\[\begin{tikzcd}
    {X' \subseteq f^{-1}(Y^\circ)} & Z & {\mathbb{P}_{Y^\circ}(W|_{Y^\circ})} \\
    & Y^\circ
    \arrow["{\eta|_{X'}}", from=1-1, to=1-2]
    \arrow["f"', from=1-1, to=2-2]
    \arrow[hook, from=1-2, to=1-3]
    \arrow["\pi", from=1-3, to=2-2]
\end{tikzcd}\]

By assumption, $\eta$ is birational onto $Z$. In particular, the generic fibers of $f$ and $\pi|_Z: Z \rightarrow Y^\circ$ are birational. Since the geometric generic fiber of $f$ is integral, the same holds for the geometric generic fiber of $\pi|_Z$. By generic flatness and openness of geometric integrality in proper flat families, there exists a dense open subset $U_0 \subseteq Y^\circ$ over which both $f$ and $\pi|_Z$ have geometrically integral fibers. Moreover, by spreading out the birational map between their generic fibers, we may, after possibly shrinking $U_0$ further, assume that the induced rational map
$$\eta_y: X_y \dashrightarrow Z_y$$
is birational for every closed point $y \in U_0$. Note that, unlike $Y \setminus Y^\circ$, the complement $Y \setminus U_0$ need not have codimension at least two.

The idea underlying the following claim already appears in the proof of \cite{LYZ}. We now make it precise.

\begin{claim}
    Let $\mathcal{J}_Z \subseteq \mathcal{O}_{\mathbb{P}_{Y^\circ}(W|_{Y^\circ})}$ be the ideal sheaf of $Z$. For every integer $d > 0$, we have
    $$K_{m_d}|_{Y^\circ} = \pi_* \mathcal{J}_Z(d).$$
\end{claim}
\begin{proof}
    Choose an open subset $U' \subseteq Y^\circ$ over which $W$ is trivial and fix a basis $s_0, \ldots, s_{r-1} \in H^0(U',W)$ of $W|_{U'}$, where $r \define \mathrm{rank}(W)$. Under the resulting identification
    $$\mathbb{P}_{U'}(W|_{U'}) \cong \mathbb{P}_{U'}^{r-1},$$
    the restriction of $\eta$ takes the form
    $$\eta(x) = \left[ s_0(x) : \cdots : s_{r-1}(x) \right]$$
    for every closed point $x \in X' \cap f^{-1}(U')$, where the values $s_i(x)$ are understood with respect to a local trivialization of $\omega_{X/Y}^{\otimes \nu}$.

    Consider a homogeneous polynomial of degree $d$ with coefficients in $H^0(U',\mathcal{O}_{U'})$, viewed as a section
    $$F \in H^0(U',\mathrm{Sym}^{[d]}(W)).$$
    By the definition of the multiplication map $m_d$, the section $m_d(F)$ is represented by the pluricanonical section obtained by evaluating $F$ at $s_0, \ldots, s_{r-1}$. Since $X$ is integral and $X' \cap f^{-1}(U')$ is dense in $f^{-1}(U')$, this section vanishes if and only if it vanishes on $X' \cap f^{-1}(U')$. Equivalently, $F$ vanishes on $\eta(X' \cap f^{-1}(U'))$ and hence, since $Z$ is endowed with the reduced scheme structure, on $Z|_{U'}$.

    Recalling that
    $$\pi_*\mathcal{O}_{\mathbb{P}_{Y^\circ}(W|_{Y^\circ})}(d) \cong \mathrm{Sym}^d(W|_{Y^\circ}) \cong \mathrm{Sym}^{[d]}(W)|_{Y^\circ},$$
    we thus obtain
    $$H^0(U',K_{m_d}) = H^0(\mathbb{P}_{U'}(W|_{U'}),\mathcal{J}_Z(d)),$$
    and the claim follows by varying the open subset $U' \subseteq Y^\circ$.
\end{proof}

Since $\mathcal{O}_{\mathbb{P}_{Y^\circ}(W|_{Y^\circ})}(1)$ is relatively ample with respect to $\pi$, for every sufficiently large integer $d > 0$, the natural map
$$\pi^*\pi_* \mathcal{J}_Z(d) \rightarrow \mathcal{J}_Z(d)$$
is surjective. Fix such an integer $d$ for the remainder of the proof. Combining the preceding claim with the defining short exact sequence of $Z$, we obtain the exact sequence
$$\pi^*(K_{m_d}|_{Y^\circ}) \otimes \mathcal{O}_{\mathbb{P}_{Y^\circ}(W|_{Y^\circ})}(-d) \rightarrow \mathcal{O}_{\mathbb{P}_{Y^\circ}(W|_{Y^\circ})} \rightarrow \mathcal{O}_Z \rightarrow 0.$$
Since $Y$ is smooth and the sheaves appearing in \eqref{equation_ses_multiplication_map} are torsion-free, we may, after possibly shrinking $Y^\circ$ further by removing a closed subset of codimension at least two in $Y$, assume that the restriction of \eqref{equation_ses_multiplication_map} to $Y^\circ$ is a short exact sequence of vector bundles. We retain the notation $Y^\circ$ for this smaller open subset and restrict $X'$, $Z$, $\eta$, and $\pi$ accordingly. We also replace $U_0$ by its intersection with the new $Y^\circ$.

By right exactness of pullback, restricting the above exact sequence to the fiber over a closed point $y \in Y^\circ$ yields the exact sequence
$$K_{m_d}(y) \otimes \mathcal{O}_{\mathbb{P}(W(y))}(-d) \rightarrow \mathcal{O}_{\mathbb{P}(W(y))} \rightarrow \mathcal{O}_{Z_y} \rightarrow 0.$$
Moreover, since the restriction of \eqref{equation_ses_multiplication_map} to $Y^\circ$ is a short exact sequence of vector bundles, its restriction to the fiber over $y$ remains exact. Consequently, the vector subspace
$$K_{m_d}(y) \subseteq \mathrm{Sym}^d(W(y))$$
cuts out $Z_y$ scheme-theoretically.

We may assume that $q \define \mathrm{rank}(K_{m_d}) > 0$. Indeed, otherwise the surjectivity of the map
$$\pi^*\pi_*\mathcal{J}_Z(d) \rightarrow \mathcal{J}_Z(d),$$
together with the preceding claim, implies that $\mathcal{J}_Z = 0$, and hence that $Z = \mathbb{P}_{Y^\circ}(W|_{Y^\circ})$. In particular, for every closed point $y \in U_0$, the fiber $X_y$ is birational to
$$Z_y = \mathbb{P}(W(y)) \cong \mathbb{P}_{\mathbb{C}}^{r-1}.$$
This contradicts our assumption that $f$ is not birationally isotrivial.

Since $Y$ is smooth, $\det K_{m_d}$ is a line bundle on $Y$. By our previous computation of the slope of $K_{m_d}$, we have
$$\deg(\det K_{m_d}) = q\mu(K_{m_d}) = qd\mu_0.$$

\medskip
\noindent\emph{Grassmannian orbits and associated global sections.}
For every closed point $y \in Y^\circ$, consider the vector subspace $K_{m_d}(y) \subseteq \mathrm{Sym}^d(W(y))$. A linear isomorphism $\phi: W(y) \rightarrow \mathbb{C}^r$ determines a point
$$(\mathrm{Sym}^d\phi)(K_{m_d}(y)) \in \mathrm{Gr}(q,\mathrm{Sym}^d(\mathbb{C}^r)),$$
where $\mathrm{Gr}(q,\mathrm{Sym}^d(\mathbb{C}^r))$ denotes the Grassmannian of $q$-dimensional subspaces of $\mathrm{Sym}^d(\mathbb{C}^r)$. Varying $\phi$ over all such isomorphisms yields a $\mathrm{GL}_r(\mathbb{C})$-orbit in $\mathrm{Gr}(q,\mathrm{Sym}^d(\mathbb{C}^r))$, which we denote by $O_y$. Our goal is to show that these orbits coincide as $y$ varies over a suitable dense open subset of $U_0$. Since $K_{m_d}(y)$ cuts out $Z_y$ scheme-theoretically and $\eta_y$ is birational for every closed point $y \in U_0$, this will imply that $f$ is birationally isotrivial. The idea underlying this approach appears in Claims 2.3 and 2.4 of \cite{VZ_Numerical_bounds}.

Consider the Plücker embedding
$$\mathrm{Gr}(q,\mathrm{Sym}^d(\mathbb{C}^r)) \hookrightarrow \mathbb{P}(\wedge^q \mathrm{Sym}^d \mathbb{C}^r),$$
where the projective space on the right-hand side is understood to parametrize lines in the vector space $\wedge^q \mathrm{Sym}^d \mathbb{C}^r$. Let $P$ be a homogeneous polynomial of degree $p > 0$ on $\wedge^q \mathrm{Sym}^d \mathbb{C}^r$. Fix a closed point $y \in Y^\circ$ and choose a generator $u \in \det K_{m_d}(y)$. For every linear map $\phi: W(y) \rightarrow \mathbb{C}^r$, not necessarily invertible, we set
$$P_{y,u}(\phi) \define P\left( (\wedge^q \mathrm{Sym}^d \phi)(u) \right).$$
Note that $P_{y,u}$ is a homogeneous polynomial of degree $pdq$ on $\Hom(W(y),\mathbb{C}^r)$, i.e., an element of $\mathrm{Sym}^{pdq}(W(y)^{\oplus r})$. Replacing $u$ by $\lambda u$ for some $\lambda \in \mathbb{C}^*$ yields
$$P_{y,\lambda u} = \lambda^p P_{y,u}.$$
Let $u^\vee \in \det K_{m_d}(y)^\vee$ be the unique element satisfying $u^\vee(u) = 1$. Since replacing $u$ by $\lambda u$ amounts to replacing $u^\vee$ by $\lambda^{-1}u^\vee$, the element
$$P_{y,u} \otimes (u^\vee)^{\otimes p}$$
is independent of the choice of the generator $u$.

Moreover, this construction varies algebraically with $y$. Indeed, upon choosing local trivializations of $W|_{Y^\circ}$ and $\det K_{m_d}|_{Y^\circ}$, the coefficients of $P_{y,u}$ are polynomial expressions in the coefficients of the local generator of $\det K_{m_d}|_{Y^\circ}$ viewed as a section of $\wedge^q \mathrm{Sym}^d(W|_{Y^\circ})$, and are therefore regular functions. Consequently, the above construction associates to every homogeneous polynomial $P$ of degree $p$ on $\wedge^q \mathrm{Sym}^d \mathbb{C}^r$ a section $\sigma_P$ of the restriction of the sheaf
\begin{equation}
    \label{equation_V_p}
    \mathrm{Sym}^{pdq}(W^{\oplus r}) \otimes (\det K_{m_d})^{-p}
\end{equation}
to $Y^\circ$. A similar construction appears in Section 4.4 of \cite{Viehweg_Moduli}.

Denote by $V_p$ the reflexive hull of the sheaf in \eqref{equation_V_p}. Since $Y$ is smooth and $\mathrm{codim}(Y \setminus Y^\circ) \geq 2$, the section $\sigma_P$ extends uniquely to a global section of $V_p$, which we again denote by $\sigma_P$. The following claim shows that the global section $\sigma_P$ detects the vanishing of the homogeneous polynomial $P$ along the orbits $O_y$ introduced above.

\begin{claim}
\label{claim_property_sigma}
    For every closed point $y \in Y^\circ$, we have $\sigma_P(y) = 0$ if and only if $P$ vanishes on $O_y$.
\end{claim}
\begin{proof}
    Assume that $\sigma_P(y) = 0$. Then $P_{y,u}$ is the zero polynomial. In particular, $P_{y,u}(\phi) = 0$ for every linear isomorphism $\phi: W(y) \rightarrow \mathbb{C}^r$, and hence $P$ vanishes on $O_y$.

    Conversely, if $P$ vanishes on $O_y$, then $P_{y,u}$ vanishes on all invertible linear maps $\phi: W(y) \rightarrow \mathbb{C}^r$. Since these form a dense open subset of the irreducible affine variety $\Hom(W(y),\mathbb{C}^r)$, we deduce that $P_{y,u}$ vanishes identically. Consequently, $\sigma_P(y) = 0$.
\end{proof}

Note that $W^{\oplus r}$ is semistable of slope $\mu_0$. Therefore, by Corollary 4.3 of \cite{GKP_Movable_curves}, the reflexive symmetric power $\mathrm{Sym}^{[pdq]}(W^{\oplus r})$ is semistable of slope $pdq\mu_0$. Since $\det K_{m_d}$ is a line bundle, we have
$$V_p \cong \mathrm{Sym}^{[pdq]}(W^{\oplus r}) \otimes (\det K_{m_d})^{-p},$$
which implies that $V_p$ is semistable. Moreover, by our previous computation of the degree of $\det K_{m_d}$, we obtain
\begin{align*}
    \mu(V_p) &= pdq\mu_0 - p \cdot \deg(\det K_{m_d}) \\
             &= pdq\mu_0 - pdq\mu_0 \\
             &= 0.
\end{align*}

\medskip
\noindent\emph{Injectivity of the evaluation map.}
We can therefore apply the following lemma to $V_p$. A similar result, in which degrees are computed with respect to an ample divisor, appears in \cite{Rössler_Semistable}.

\begin{lemma}
\label{lemma_injective_evaluation}
    Let $V$ be a nonzero torsion-free coherent sheaf on a smooth integral projective variety $Y$ and let $D$ be a nef and big divisor on $Y$. Assume that $V$ is semistable with respect to $D^{\dim(Y)-1}$ and that $\mu_D(V) = 0$. Then there exists a non-empty open subset $U_V \subseteq Y$ such that, for every closed point $y \in U_V$, the evaluation map
    $$H^0(Y,V) \rightarrow V(y)$$
    is injective.
\end{lemma}

We postpone the proof of this lemma and first complete the proof of Theorem \ref{theorem_strict_arakelov_inequality}. For every integer $p > 0$, denote by $U_p \subseteq Y$ the non-empty open subset obtained by applying Lemma \ref{lemma_injective_evaluation} to $V_p$. Since $U_0$ and the subsets $U_p$ are open and dense in $Y(\mathbb{C})$ with respect to the complex analytic topology, the Baire category theorem implies that the countable intersection
$$U_0 \cap \bigcap_{p > 0} U_p$$
is non-empty. Choose a closed point $y_0$ in this intersection.

Let $P$ be a homogeneous polynomial of degree $p > 0$ vanishing on $O_{y_0}$. By Claim \ref{claim_property_sigma}, we have $\sigma_P(y_0) = 0$. Since $y_0 \in U_p$, Lemma \ref{lemma_injective_evaluation} implies that $\sigma_P$ is identically zero. Applying Claim \ref{claim_property_sigma} once more, we deduce that $P$ vanishes on $O_y$ for every closed point $y \in Y^\circ$. Consequently, for every closed point $y \in Y^\circ$, we have
$$O_y \subseteq \bigcap_{\substack{P \text{ homogeneous} \\ P|_{O_{y_0}} = 0}} V(P) = \overline{O_{y_0}},$$
where the closure is taken in $\mathbb{P}(\wedge^q \mathrm{Sym}^d \mathbb{C}^r)$ with respect to the Zariski topology.

Let $U' \subseteq U_0$ be an open neighborhood of $y_0$ over which $W$ is trivial. Upon fixing a trivialization of $W|_{U'}$, the subbundle
$$K_{m_d}|_{U'} \subseteq \mathrm{Sym}^d(W|_{U'})$$
defines a morphism
$$\Psi: U' \rightarrow \mathrm{Gr}(q,\mathrm{Sym}^d \mathbb{C}^r), \quad y \mapsto K_{m_d}(y).$$
By construction, $\Psi(y) \in O_y$ for every closed point $y \in U'$. In particular, by the preceding argument, $\Psi(U') \subseteq \overline{O_{y_0}}$. Since the orbits of an algebraic group action are locally closed (see Proposition~1.11 of \cite{Brion_actions_algebraic_groups}), $O_{y_0}$ is open in its closure. Moreover, since $\Psi(y_0) \in O_{y_0}$, the inverse image $\Psi^{-1}(O_{y_0})$ is a non-empty open subset of $U'$. For every closed point $y$ in this open subset, we have $\Psi(y) \in O_y \cap O_{y_0}$ and hence $O_y = O_{y_0}.$

\medskip
\noindent\emph{Constancy of the orbits.}
Thus, for every choice of closed points $y_1,y_2 \in \Psi^{-1}(O_{y_0})$, we have $O_{y_1} = O_{y_2}$. By construction of the orbits, there exists a linear isomorphism $W(y_1) \rightarrow W(y_2)$ whose $d$-th symmetric power maps $K_{m_d}(y_1)$ onto $K_{m_d}(y_2)$. Since these vector subspaces cut out $Z_{y_1}$ and $Z_{y_2}$ scheme-theoretically, respectively, we obtain an isomorphism
$$Z_{y_1} \cong Z_{y_2}.$$
Moreover, since $\Psi^{-1}(O_{y_0}) \subseteq U_0$, the fibers $X_{y_1}$ and $X_{y_2}$ are birational to $Z_{y_1}$ and $Z_{y_2}$, respectively, and hence are birational to one another. Consequently, the fibers of $f$ over the non-empty open subset $\Psi^{-1}(O_{y_0})$ are pairwise birational. This contradicts our assumption that $f$ is not birationally isotrivial and completes the proof, modulo Lemma \ref{lemma_injective_evaluation}.

\begin{proof}[Proof of Lemma \ref{lemma_injective_evaluation}]
    Let $m \define \dim(Y)$. Throughout this proof, we compute degrees and slopes with respect to $D^{m-1}$. By Kodaira's lemma (see Corollary~2.2.7 of \cite{Lazarsfeld_Positivity_I}), there exist an ample $\mathbb{Q}$-divisor $A$ and an effective $\mathbb{Q}$-divisor $E$ such that
    $$D \equiv_{\mathbb{Q}} A+E.$$
    Let $N$ be a prime divisor not contained in the support of $E$. If $m=1$, we clearly have $\deg(N) > 0$. Thus, assume that $m > 1$ and compute
    $$D^{m-1}.N - A^{m-1}.N = \sum_{i=0}^{m-2} D^{m-2-i}.A^i.E.N \geq 0,$$
    where the inequality follows from the nefness of $D$ and $A$ and the fact that $E$ and $N$ have no common irreducible components. Consequently,
    $$D^{m-1}.N \geq A^{m-1}.N > 0,$$
    where the strict inequality follows from the ampleness of $A$. Hence, every effective divisor of degree zero is supported on $\mathrm{supp}(E)$.

    If $\mathrm{rank}(V) = 1$, there exists an open subset $U \subseteq Y$ such that $\mathrm{codim}(Y \setminus U) \geq 2$ and $V|_U$ is a line bundle. Since $\deg(V^{\vee\vee}) = \deg(V) = 0$, the zero divisor of any nonzero global section of $V^{\vee\vee}$ is supported on $\mathrm{supp}(E)$. In particular, every nonzero global section of $V$ is nowhere vanishing on $U \setminus \mathrm{supp}(E)$. Setting $U_V \define U \setminus \mathrm{supp}(E)$ concludes the rank-one case.

    Now assume that $\mathrm{rank}(V) > 1$. We may further assume that $H^0(Y,V) \neq 0$, since otherwise there is nothing to prove. Choose global sections $s_1, \ldots, s_t \in H^0(Y,V)$ that are generically linearly independent and such that $t$ is maximal with this property. Let $V' \subseteq V$ be the saturation of the subsheaf generated by $s_1, \ldots, s_t$. By maximality of $t$ and saturation of $V'$ in $V$, we have $H^0(Y,V') = H^0(Y,V)$. Furthermore, the nonzero global section
    $$s_1 \wedge \cdots \wedge s_t \in H^0(Y,\det V')$$
    yields $\deg(\det V') \geq 0$ by nefness of $D$. On the other hand, the semistability of $V$ implies that
    $$\deg(\det V') = \deg(V') \leq 0.$$
    Consequently, $\deg(\det V') = 0$. Applying the rank-one case to $\det V'$, we deduce that
    $$H^0(Y,\det V') = \mathbb{C} \cdot s_1 \wedge \cdots \wedge s_t.$$

    Let $s \in H^0(Y,V)$ be a global section. By maximality of $t$, we can write
    $$s = \sum_{i=1}^t a_i s_i$$
    at the generic point of $Y$, where $a_i \in \mathbb{C}(Y)$. Since
    $$s_1 \wedge \cdots \wedge s_{i-1} \wedge s \wedge s_{i+1} \wedge \cdots \wedge s_t = a_i \cdot s_1 \wedge \cdots \wedge s_t$$
    is a global section of $\det V'$ for every $1 \leq i \leq t$, we conclude that $a_i \in \mathbb{C}$ for all $1 \leq i \leq t$. This shows that the global sections $s_1, \ldots, s_t$ form a basis of the complex vector space $H^0(Y,V)$. Taking $U_V$ to be a dense open subset of the locally free locus of $V$ over which the evaluations of $s_1, \ldots, s_t$ remain linearly independent concludes the proof.
\end{proof}

This also concludes the proof of Theorem \ref{theorem_strict_arakelov_inequality}.
\end{proof}

\begin{remark}
    We emphasize that the proof of Theorem \ref{theorem_strict_arakelov_inequality} does not rely on the explicit value of the coefficient appearing in the Arakelov inequality. The preceding proof provides a general approach to establishing strictness in slope inequalities whose upper bounds depend linearly on the pluricanonical exponent.
\end{remark}

Comparing Theorem \ref{theorem_strict_arakelov_inequality} with Theorem~1.6 of \cite{LYZ}, we observe that nefness and bigness of $K_Y+S$ are not explicitly assumed in the case of a one-dimensional base. The absence of this assumption is explained by the following result.

\begin{theorem}[{\cite[Theorem~1.1]{LYZ}}]
    Let $f:X \rightarrow Y$ be a semistable family of $n$-dimensional varieties over a smooth projective curve $Y$ that is not birationally isotrivial, and denote by $F$ its general fiber. If either $\kappa(F) = \dim(F)$ or $F$ admits a good minimal model, then $\deg(K_Y+S) > 0$.
\end{theorem}

Since a divisor on a smooth projective curve is nef and big if and only if it has positive degree, the positivity assumption in Theorem \ref{theorem_strict_arakelov_inequality} is automatically satisfied in this setting. As the following example illustrates, this is no longer the case over a higher-dimensional base, and the strict Arakelov inequality may fail if this assumption is omitted.

\begin{example}
    Consider a non-isotrivial semistable family of curves $g:T \rightarrow B$, where $B$ is a smooth projective curve, $T$ is a smooth projective surface, and the smooth fibers of $g$ have genus at least two (see Section \ref{section_optimality} for the construction of such a family). Let $E$ be an elliptic curve and set
    $$X \define T \times E, \quad Y \define B \times E \quad \text{and} \quad f \define g \times \mathrm{id}_E.$$
    Note that $f$ is semistable and not birationally isotrivial. Since the tricanonical bundle of a smooth projective curve of genus at least two is very ample, the sheaf $W \define f_*\omega_{X/Y}^{\otimes 3}$ induces a rational $Y$-map
    $$\eta:X \dashrightarrow \mathbb{P}_Y(W)$$
    that is birational onto its image. Denote by $S_B$ the reduced discriminant divisor of $g$ and by $p_B:Y \rightarrow B$ the projection onto the first factor. Since $K_E \sim 0$ and $S=p_B^*S_B$, we have
    $$K_Y+S \sim p_B^*(K_B+S_B).$$
    Moreover, by Lemma~30.5.2 of \cite{Stacks}, we have
    $$W \cong p_B^*(g_*\omega_{T/B}^{\otimes 3}).$$
    Consequently,
    $$c_1(W).(K_Y+S) = 0 \quad \text{and} \quad (K_Y+S)^2 = 0.$$
    In particular, $K_Y+S$ is nef but not big, and both sides of \eqref{equation_strict_arakelov_inequality} vanish. Thus, the strict Arakelov inequality may fail if the bigness assumption is omitted, even when $K_Y+S$ is nef.
\end{example}

Let us furthermore show that, for families over a surface, nefness and bigness of $K_Y+S$ are not only sufficient but also necessary for the strict Arakelov inequality to hold for all birational pluricanonical subsystems.

Let $f:X \rightarrow Y$ be a semistable family of $n$-dimensional varieties over an $m$-dimensional base that is not birationally isotrivial. Assume that, for some integer $\nu > 0$, the relative $\nu$-canonical linear system induces a rational $Y$-map that is birational onto its image. Moreover, assume that the strict inequality \eqref{equation_strict_arakelov_inequality} holds for every nonzero torsion-free coherent subsheaf $W \subseteq f_*\omega_{X/Y}^{\otimes \nu}$ such that the $Y$-rational map associated with $f^*W \rightarrow \omega_{X/Y}^{\otimes \nu}$ is birational onto its image.

We first establish that
\begin{equation}
\label{equation_inequality_effective_divisor}
    Z.(K_Y+S)^{m-1} \geq 0
\end{equation}
for every prime divisor $Z$ on $Y$. Indeed, fix a subsheaf $W$ as above and, for every integer $\ell > 0$, consider the inclusion
$$W(-\ell Z) \hookrightarrow W \subseteq f_*\omega_{X/Y}^{\otimes \nu}.$$
Since $W(-\ell Z)$ and $W$ determine the same space of pluricanonical sections at the generic point of $Y$, the rational $Y$-map induced by $W(-\ell Z)$ is again birational onto its image. Hence, the strict Arakelov inequality also holds for $W(-\ell Z)$. On the other hand, we have
$$\mu(W(-\ell Z)) = \mu(W)-\ell \cdot Z.(K_Y+S)^{m-1}.$$
If $Z.(K_Y+S)^{m-1} < 0$, the slope of $W(-\ell Z)$ tends to infinity as $\ell \rightarrow \infty$, whereas the right-hand side of \eqref{equation_strict_arakelov_inequality} remains unchanged, a contradiction. This establishes \eqref{equation_inequality_effective_divisor}.

Furthermore, by Viehweg's weak positivity theorem (see Corollary~4.3 of \cite{Popa_Schnell_Pluricanonical}), the sheaf $f_*\omega_{X/Y}^{\otimes \nu}$ is weakly positive. In particular, its determinant is pseudo-effective. By \eqref{equation_inequality_effective_divisor} and continuity of the intersection product, we therefore have
$$\mu(f_*\omega_{X/Y}^{\otimes \nu}) \geq 0.$$
Applying the strict Arakelov inequality to the entire direct image sheaf, we obtain
$$0 \leq \mu(f_*\omega_{X/Y}^{\otimes \nu}) < \frac{n \cdot \nu \cdot \rank(\KS_f)}{m \cdot (\rank(\KS_f)+1)} \cdot (K_Y+S)^m,$$
and hence $(K_Y+S)^m > 0$.

Specializing to the case where $Y$ is a surface, \eqref{equation_inequality_effective_divisor} implies that $K_Y+S$ is nef. Since, moreover, $(K_Y+S)^2 > 0$, we conclude that $K_Y+S$ is big. Thus, under the remaining assumptions of Theorem \ref{theorem_strict_arakelov_inequality}, nefness and bigness of $K_Y+S$ characterize the validity of the strict Arakelov inequality for all birational pluricanonical subsystems when the base is a surface.

\section{Optimality of the Arakelov inequality for families of variation one}
\label{section_optimality}

In \cite{LYZ}, the authors sketch the construction of a semistable family $f:X \rightarrow Y$ of $n$-dimensional varieties over a smooth projective curve, together with a sequence of subbundles $W_{<,\nu} \subseteq f_* \omega_{X/Y}^{\otimes \nu}$ such that the evaluation $f^*W_{<,\nu} \rightarrow \omega_{X/Y}^{\otimes \nu}$ induces a $Y$-rational map
$$\eta: X \dashrightarrow \mathbb{P}_Y(W_{<,\nu})$$
that is birational onto its image, and
$$\lim_{\nu \rightarrow \infty} \frac{\mu(W_{<,\nu})}{\nu} = \frac{n}{2} \cdot \deg(K_Y+S).$$
This establishes the asymptotic optimality of their coefficient in the case of families over curves.

We now show that, among semistable families of variation one with arbitrary prescribed fiber and base dimensions, the coefficient in the Arakelov inequality of Theorem~\ref{theorem_arakelov_inequality} is optimal for every integer $\nu > 0$, and that the coefficient in the strict Arakelov inequality of Theorem~\ref{theorem_strict_arakelov_inequality} is asymptotically optimal as $\nu \rightarrow \infty$.

\begin{proof}[Proof of Theorem \ref{theorem_arakelov_optimality}]
Our construction is an adaptation of the construction sketched in \cite{LYZ}. 

\medskip
\noindent\emph{Families of curves over curves.}
Consider a non-isotrivial semistable family of curves $g:T \rightarrow B$, where $B$ is a smooth projective curve, $T$ is a smooth projective surface, the smooth fibers of $g$ have genus at least two, and the singular fibers are simple normal crossing divisors. To obtain such a family, we start with a semistable extension of a family of curves coming from a Teichm\"uller curve in the sense of Section~1.4 of \cite{Möller_Teichmüller}. By Lemma~5.3 of \cite{Yuan_Vojta}, we can pass to a finite cover of the base that is unramified away from the discriminant locus and ramified with index two over it. Resolving the resulting singularities as in Example~1.1.3 of \cite{Hartl_Semistability} yields a family with the desired properties.

Lemma~3.1 of \cite{Möller_Teichmüller} produces a line subbundle $L \subseteq g_*\omega_{T/B}$ satisfying
$$\mu(L) = \deg(L) = \frac{1}{2}\deg(K_B+S_B),$$
where $S_B$ denotes the reduced discriminant divisor of $g$.

For every integer $\nu > 2$, set
$$W'_{<,\nu} \define L^{\otimes(\nu-3)} \otimes g_*\omega_{T/B}^{\otimes 3}.$$
Multiplication of relative pluricanonical sections yields injective maps
\begin{equation}
    \label{equation_map_W_<_nu}
    W'_{<,\nu} \hookrightarrow g_*\omega_{T/B}^{\otimes \nu}.
\end{equation}
Consequently, we may view $W'_{<,\nu}$ as a torsion-free coherent subsheaf of $g_*\omega_{T/B}^{\otimes \nu}$.

For a general closed point $b \in B$, choose a nonzero element $\alpha_b \in L(b)$, viewed as a global section of $\omega_{T_b}$. Furthermore, fix a basis $s_1, \ldots, s_N$ of the complex vector space $H^0(T_b,\omega_{T_b}^{\otimes 3})$. The restriction to $T_b$ of the rational $B$-map induced by $W'_{<,\nu}$ is then given by
$$t \mapsto \left[ \alpha_b^{\nu-3}(t)s_1(t) : \cdots : \alpha_b^{\nu-3}(t)s_N(t) \right]$$
on the open subset of $T_b$ where $\alpha_b$ does not vanish. Cancelling the common factor $\alpha_b^{\nu-3}$, we see that this rational map coincides with the tricanonical map of $T_b$. Since $T_b$ is a smooth projective curve of genus at least two, $\omega_{T_b}^{\otimes 3}$ is very ample. Hence, the rational $B$-map induced by $W'_{<,\nu}$ is birational onto its image.

We compute
$$\mu(W'_{<,\nu}) = (\nu-3)\deg(L) + \mu(g_*\omega_{T/B}^{\otimes 3}) = \nu\deg(L)-c,$$
where
$$c \define 3\deg(L)-\mu(g_*\omega_{T/B}^{\otimes 3}) > 0,$$
and the strict positivity of $c$ follows from Theorem \ref{theorem_strict_arakelov_inequality}. We thus obtain
$$\lim_{\nu \rightarrow \infty} \frac{\mu(W'_{<,\nu})}{\nu} = \lim_{\nu \rightarrow \infty} \left(\frac{1}{2} \cdot \deg(K_B+S_B) - \frac{c}{\nu}\right) = \frac{1}{2} \cdot \deg(K_B+S_B).$$
This establishes asymptotic optimality in the case of a family of curves over a curve.

\medskip
\noindent\emph{Increasing the fiber dimension.}
To construct a family with $n$-dimensional fibers, consider the $n$-fold self-fiber product
$$T^{(n)} \define \underbrace{T \times_B \cdots \times_B T}_{\text{$n$ factors}}$$
and denote by $g^{(n)}:T^{(n)} \rightarrow B$ the resulting morphism. Since the singular fibers of $g$ are simple normal crossing divisors, applying Proposition~2.1 of \cite{Hartl_Semistability} inductively yields a projective resolution
$$\rho:T_n \rightarrow T^{(n)}$$
such that the induced family $h \define g^{(n)} \circ \rho:T_n \rightarrow B$ is semistable with simple normal crossing singular fibers. Indeed, the construction in loc. cit. consists of successively blowing up irreducible components of the singular fibers of the respective fiber products and can therefore be carried out globally over $B$. In particular, $\rho$ is an isomorphism over $B \setminus S_B$.

Recall that semistable families over curves are mild in the sense of Definition~4.1 of \cite{Viehweg_Compactifications}. Since fiber products of mild morphisms are again mild by Lemma~4.2 of loc. cit., the variety $T^{(n)}$ has only rational Gorenstein singularities and hence only canonical singularities. Consequently, for every integer $\nu > 0$, we have
$$\rho_*\omega_{T_n/B}^{\otimes \nu} \cong \omega_{T^{(n)}/B}^{\otimes \nu}.$$

Denoting by $q_i:T^{(n)} \rightarrow T$ the projection onto the $i$-th factor, we have
$$\omega_{T^{(n)}/B} \cong \bigotimes_{i=1}^n q_i^*\omega_{T/B}$$
by adjunction (see also the discussion preceding Corollary~5.6 of \cite{Viehweg_Compactifications}). Combining the preceding observations with Lemma 30.5.2 of \cite{Stacks} and the projection formula, we have
\begin{align*}
    h_*\omega_{T_n/B}^{\otimes \nu}
    &\cong g^{(n)}_*\rho_*\omega_{T_n/B}^{\otimes \nu} \\
    &\cong g^{(n)}_*\omega_{T^{(n)}/B}^{\otimes \nu} \\
    &\cong g^{(n)}_*\left(\bigotimes_{i=1}^n q_i^*\omega_{T/B}^{\otimes \nu}\right) \\
    &\cong \left(g_*\omega_{T/B}^{\otimes \nu}\right)^{\otimes n}.
\end{align*}
This is an instance of the self-fiber product construction used in the theory of weak positivity (see, e.g., Chapter 6 of \cite{Viehweg_Moduli}). Tensoring the injections in \eqref{equation_map_W_<_nu}, we obtain an inclusion
$${W'}_{<,\nu}^{\otimes n} \subseteq h_*\omega_{T_n/B}^{\otimes \nu}$$
for every integer $\nu > 2$. By our previous slope computation, we have
$$\mu({W'}_{<,\nu}^{\otimes n}) = n\mu(W'_{<,\nu}) = n\nu\deg(L)-nc.$$

Over a general closed point $b \in B$, the rational map induced by ${W'}_{<,\nu}^{\otimes n}$ coincides with the product of the tricanonical embeddings of the $n$ factors of $T_b^n$, followed by the Segre embedding. Consequently, the rational $B$-map induced by ${W'}_{<,\nu}^{\otimes n}$ is birational onto its image.

Moreover, the family $h$ has variation one. Indeed, suppose otherwise. Then, for general closed points $b_1,b_2 \in B$, the products $T_{b_1}^n$ and $T_{b_2}^n$ are birational and hence isomorphic since they are canonically polarized. Composing such an isomorphism with a projection onto one of the factors of $T_{b_2}^n$ yields a surjective morphism $T_{b_1}^n \rightarrow T_{b_2}$ whose restriction to some factor, after fixing points in the remaining factors, is non-constant. Since $T_{b_1}$ and $T_{b_2}$ have the same genus, which is at least two, the Riemann--Hurwitz formula implies that this restriction is an isomorphism. This contradicts the non-isotriviality of $g$. Consequently, $\mathrm{var}(h)=1$.

\medskip
\noindent\emph{Increasing the base dimension.}
We now increase the dimension of the base by taking products with fixed curves. Let $C_2, \ldots, C_m$ be smooth projective curves of genus at least two and set
$$Y \define B \times C_2 \times \cdots \times C_m.$$
Denote by $p_1:Y \rightarrow B$ and $p_i:Y \rightarrow C_i$ the projections onto the respective factors. Set
$$X \define T_n \times C_2 \times \cdots \times C_m$$
and consider the resulting family
$$f \define h \times \mathrm{id}_{C_2} \times \cdots \times \mathrm{id}_{C_m}:X \rightarrow Y.$$
By construction, $f$ is semistable with reduced discriminant divisor
$$S = S_B \times C_2 \times \cdots \times C_m.$$
Since the family is obtained from $h$ by base change along $p_1$, and the general fibers of $h$ are canonically polarized, we have $\mathrm{var}(f)=1$. Moreover,
$$K_Y+S = p_1^*(K_B+S_B) + \sum_{i=2}^m p_i^*K_{C_i},$$
which is ample since $\deg(K_B+S_B)>0$ and the curves $C_2, \ldots, C_m$ are of genus at least two. In particular, $K_Y+S$ is nef and big.

By Lemma 30.5.2 of \cite{Stacks}, we have
$$f_*\omega_{X/Y}^{\otimes \nu} \cong p_1^*(h_*\omega_{T_n/B}^{\otimes \nu}).$$
Consider the torsion-free coherent subsheaf
$$W_{<,\nu} \define p_1^*({W'}_{<,\nu}^{\otimes n}) \subseteq f_*\omega_{X/Y}^{\otimes \nu}.$$ Since the birationality of the induced rational map is preserved under this base change, the subsheaf $W_{<,\nu}$ satisfies the hypotheses of Theorem \ref{theorem_strict_arakelov_inequality}.

We compute
\begin{align*}
    (K_Y+S)^m
    &= \left(p_1^*(K_B+S_B) + \sum_{i=2}^m p_i^*K_{C_i}\right)^m \\
    &= m! \cdot \deg(K_B+S_B) \cdot \prod_{i=2}^m \deg(K_{C_i}),
\end{align*}
where the second equality follows from the fact that the square of a divisor pulled back from a curve vanishes. Similarly, for every nonzero vector bundle $V$ on $B$, we have
\begin{align*}
    \mu(p_1^*V)
    &= \frac{p_1^*c_1(V).(K_Y+S)^{m-1}}{\mathrm{rank}(V)} \\
    &= (m-1)! \cdot \mu(V) \cdot \prod_{i=2}^m \deg(K_{C_i}) \\
    &= \frac{\mu(V)}{m\deg(K_B+S_B)} \cdot (K_Y+S)^m,
\end{align*}
where the slope on the left-hand side is computed with respect to $(K_Y+S)^{m-1}$ and the slope of $V$ is computed on $B$.

Applying this computation to $V={W'}_{<,\nu}^{\otimes n}$, we obtain
\begin{align*}
    \mu(W_{<,\nu})
    &= \frac{n\nu\deg(L)-nc}{m\deg(K_B+S_B)} \cdot (K_Y+S)^m \\
    &= \frac{n\nu}{2m} \cdot (K_Y+S)^m
    - \frac{nc}{m\deg(K_B+S_B)} \cdot (K_Y+S)^m.
\end{align*}
Consequently,
$$\lim_{\nu \rightarrow \infty} \frac{\mu(W_{<,\nu})}{\nu} = \frac{n}{2m} \cdot (K_Y+S)^m.$$
Since $\rank(\KS_f) = \mathrm{var}(f) = 1$, this establishes the asymptotic optimality of the coefficient appearing in Theorem~\ref{theorem_strict_arakelov_inequality}.

\medskip
\noindent\emph{Attaining equality in the Arakelov inequality.}
Finally, we establish optimality of the coefficient appearing in Theorem \ref{theorem_arakelov_inequality} for every integer $\nu > 0$. The inclusion $L \subseteq g_*\omega_{T/B}$ induces, by multiplication of relative pluricanonical sections, an injection
$$L^{\otimes \nu} \hookrightarrow g_*\omega_{T/B}^{\otimes \nu},$$
yielding a torsion-free coherent subsheaf
$$W_{\leq,\nu} \define p_1^*(L^{\otimes n\nu}) \subseteq f_*\omega_{X/Y}^{\otimes \nu}.$$
As before, we compute
\begin{align*}
    \mu(W_{\leq,\nu})
    &= \frac{n\nu\deg(L)}{m\deg(K_B+S_B)} \cdot (K_Y+S)^m \\
    &= \frac{n\nu}{2m} \cdot (K_Y+S)^m.
\end{align*}
Thus, equality in Theorem \ref{theorem_arakelov_inequality} is attained for every integer $\nu > 0$, completing the proof.
\end{proof}

\bibliographystyle{amsalpha}
\bibliography{biblio}

@article{LYZ,
    author        = {Lu, Xin and Yang, Jinbang and Zuo, Kang},
    title         = {Strict {Arakelov} inequality for a family of varieties of general
                     type},
    journal       = {Electronic Research Archive},
    year          = {2022},
    volume        = {30},
    number        = {7},
    pages         = {2643--2662},
    doi           = {10.3934/era.2022135}
}

@article{LTZ,
    author        = {Lu, Jun and Tan, Sheng-Li and Zuo, Kang},
    title         = {Canonical class inequality for fibred spaces},
    journal       = {Mathematische Annalen},
    year          = {2017},
    volume        = {368},
    number        = {3--4},
    pages         = {1311--1332},
    doi           = {10.1007/s00208-016-1474-2}
}

@article{Simpson_Higgs,
    author        = {Simpson, Carlos T.},
    title         = {{Higgs} bundles and local systems},
    journal       = {Publications Math\'{e}matiques de l'IH\'{E}S},
    year          = {1992},
    volume        = {75},
    pages         = {5--95},
    doi           = {10.1007/BF02699491}
}

@article{GKP_Movable_curves,
    author        = {Greb, Daniel and Kebekus, Stefan and Peternell, Thomas},
    title         = {Movable curves and semistable sheaves},
    journal       = {International Mathematics Research Notices},
    year          = {2016},
    volume        = {2016},
    number        = {2},
    pages         = {536--570},
    doi           = {10.1093/imrn/rnv126}
}

@article{VZ_Numerical_bounds,
    author        = {Viehweg, Eckart and Zuo, Kang},
    title         = {Numerical bounds for semi-stable families of curves or of certain
                     higher-dimensional manifolds},
    journal       = {Journal of Algebraic Geometry},
    year          = {2006},
    volume        = {15},
    number        = {4},
    pages         = {771--791},
    doi           = {10.1090/S1056-3911-05-00423-6}
}

@book{Viehweg_Moduli,
    author        = {Viehweg, Eckart},
    title         = {Quasi-projective Moduli for Polarized Manifolds},
    series        = {Ergebnisse der Mathematik und ihrer Grenzgebiete. 3. Folge},
    volume        = {30},
    publisher     = {Springer-Verlag},
    address       = {Berlin, Heidelberg},
    year          = {1995},
    doi           = {10.1007/978-3-642-79745-3}
}

@article{Rössler_Semistable,
    author        = {R{\"o}ssler, Damian},
    title         = {Strongly semistable sheaves and the {Mordell--Lang} conjecture over
                     function fields},
    journal       = {Mathematische Zeitschrift},
    year          = {2020},
    volume        = {294},
    number        = {3--4},
    pages         = {1035--1049},
    doi           = {10.1007/s00209-019-02306-9}
}

@article{Brion_actions_algebraic_groups,
    author        = {Brion, Michel},
    title         = {Introduction to actions of algebraic groups},
    journal       = {Les cours du CIRM},
    year          = {2010},
    volume        = {1},
    number        = {1},
    pages         = {1--22},
    doi           = {10.5802/ccirm.1}
}

@book{Lazarsfeld_Positivity_I,
    author        = {Lazarsfeld, Robert},
    title         = {Positivity in Algebraic Geometry {I}: Classical Setting: Line
                     Bundles and Linear Series},
    series        = {Ergebnisse der Mathematik und ihrer Grenzgebiete. 3. Folge},
    volume        = {48},
    publisher     = {Springer-Verlag},
    address       = {Berlin, Heidelberg},
    year          = {2004},
    doi           = {10.1007/978-3-642-18808-4}
}

@article{Möller_Teichmüller,
    author        = {M{\"o}ller, Martin},
    title         = {Variations of {Hodge} structures of a {Teichm\"uller} curve},
    journal       = {Journal of the American Mathematical Society},
    year          = {2006},
    volume        = {19},
    number        = {2},
    pages         = {327--344},
    doi           = {10.1090/S0894-0347-05-00512-6}
}

@misc{Stacks,
    author        = {{The Stacks Project Authors}},
    title         = {{Stacks Project}},
    year          = {2026},
    howpublished  = {\url{https://stacks.math.columbia.edu}},
    shorthand     = {Stacks}
}

@misc{Yuan_Vojta,
    author        = {Yuan, Xinyi},
    title         = {On {Vojta}'s proof of the {Mordell} conjecture},
    year          = {2025},
    howpublished  = {Preprint, arXiv:2508.11888},
    eprint        = {2508.11888},
    archivePrefix = {arXiv},
    primaryClass  = {math.NT},
    url           = {https://arxiv.org/abs/2508.11888}
}

@article{Hartl_Semistability,
    author        = {Hartl, Urs T.},
    title         = {Semi-stability and base change},
    journal       = {Archiv der Mathematik},
    year          = {2001},
    volume        = {77},
    number        = {3},
    pages         = {215--221},
    doi           = {10.1007/PL00000484}
}

@article{Viehweg_Compactifications,
    author        = {Viehweg, Eckart},
    title         = {Compactifications of smooth families and of moduli spaces of
                     polarized manifolds},
    journal       = {Annals of Mathematics},
    year          = {2010},
    volume        = {172},
    number        = {2},
    pages         = {809--910},
    doi           = {10.4007/annals.2010.172.809}
}

@article{Ein_Fujita_approximation,
    author        = {Ein, Lawrence and Lazarsfeld, Robert and Musta{\c{t}}{\u{a}}, Mircea
                     and Nakamaye, Michael and Popa, Mihnea},
    title         = {Asymptotic invariants of line bundles},
    journal       = {Pure and Applied Mathematics Quarterly},
    year          = {2005},
    volume        = {1},
    number        = {2},
    pages         = {379--403},
    doi           = {10.4310/PAMQ.2005.v1.n2.a8}
}

@book{Fulton_Intersection_Theory,
    author        = {Fulton, William},
    title         = {Intersection Theory},
    series        = {Ergebnisse der Mathematik und ihrer Grenzgebiete. 3. Folge},
    volume        = {2},
    edition       = {2},
    publisher     = {Springer-Verlag},
    address       = {New York},
    year          = {1998},
    doi           = {10.1007/978-1-4612-1700-8}
}

@article{Kawamata_Minimal_Models,
    author        = {Kawamata, Yujiro},
    title         = {Minimal models and the {Kodaira} dimension of algebraic fiber spaces},
    journal       = {Journal f{\"u}r die reine und angewandte Mathematik},
    year          = {1985},
    volume        = {363},
    pages         = {1--46},
    doi           = {10.1515/crll.1985.363.1}
}

@article{Taji_Birational_Geometry,
    author        = {Taji, Behrouz},
    title         = {Birational geometry of smooth families of varieties admitting good
                     minimal models},
    journal       = {European Journal of Mathematics},
    year          = {2023},
    volume        = {9},
    number        = {4},
    pages         = {88},
    doi           = {10.1007/s40879-023-00681-6}
}

@article{Patakfalvi_Xu_CM,
    author        = {Patakfalvi, Zsolt and Xu, Chenyang},
    title         = {Ampleness of the {CM} line bundle on the moduli space of canonically
                     polarized varieties},
    journal       = {Algebraic Geometry},
    year          = {2017},
    volume        = {4},
    number        = {1},
    pages         = {29--39},
    doi           = {10.14231/AG-2017-002}
}

@article{Popa_Schnell_Pluricanonical,
    author        = {Popa, Mihnea and Schnell, Christian},
    title         = {On direct images of pluricanonical bundles},
    journal       = {Algebra \& Number Theory},
    year          = {2014},
    volume        = {8},
    number        = {9},
    pages         = {2273--2295},
    doi           = {10.2140/ant.2014.8.2273}
}

@article{Guenancia_Taji_Orbifold,
    author        = {Guenancia, Henri and Taji, Behrouz},
    title         = {Orbifold stability and {Miyaoka--Yau} inequality for minimal pairs},
    journal       = {Geometry \& Topology},
    year          = {2022},
    volume        = {26},
    number        = {4},
    pages         = {1435--1482},
    doi           = {10.2140/gt.2022.26.1435}
}

@article{Boij_Smith_Hilbert,
    author        = {Boij, Mats and Smith, Gregory G.},
    title         = {Cones of {Hilbert} functions},
    journal       = {International Mathematics Research Notices},
    year          = {2015},
    volume        = {2015},
    number        = {20},
    pages         = {10314--10338},
    doi           = {10.1093/imrn/rnu265}
}

@article{Park_Logarithmic_base_change,
    author        = {Park, Sung Gi},
    title         = {Logarithmic base change theorem and smooth descent of positivity of
                     log canonical divisor},
    journal       = {Algebra \& Number Theory},
    year          = {2026},
    volume        = {20},
    number        = {3},
    pages         = {445--476},
    doi           = {10.2140/ant.2026.20.445}
}

@incollection{VZ_Base_spaces,
    author        = {Viehweg, Eckart and Zuo, Kang},
    title         = {Base spaces of non-isotrivial families of smooth minimal models},
    booktitle     = {Complex Geometry: Collection of Papers Dedicated to {Hans Grauert}},
    editor        = {Bauer, Ingrid and Catanese, Fabrizio and Peternell, Thomas and
                     Kawamata, Yujiro and Siu, Yum-Tong},
    publisher     = {Springer-Verlag},
    address       = {Berlin, Heidelberg},
    year          = {2002},
    pages         = {279--328},
    doi           = {10.1007/978-3-642-56202-0_16}
}

@book{Esnault_Viehweg_Vanishing,
    author        = {Esnault, H{\'e}l{\`e}ne and Viehweg, Eckart},
    title         = {Lectures on Vanishing Theorems},
    series        = {DMV Seminar},
    volume        = {20},
    publisher     = {Birkh{\"a}user},
    address       = {Basel},
    year          = {1992},
    doi           = {10.1007/978-3-0348-8600-0}
}

@article{Simpson_Harmonic_Bundles,
    author        = {Simpson, Carlos T.},
    title         = {Harmonic bundles on noncompact curves},
    journal       = {Journal of the American Mathematical Society},
    year          = {1990},
    volume        = {3},
    number        = {3},
    pages         = {713--770},
    doi           = {10.1090/S0894-0347-1990-1040197-8}
}

@misc{Shentu_Arakelov_Pairs,
    author        = {Shentu, Junchao},
    title         = {{Arakelov} inequality for families of pairs},
    year          = {2026},
    eprint        = {2605.24323},
    archivePrefix = {arXiv},
    primaryClass  = {math.AG},
    note          = {arXiv:2605.24323},
    url           = {https://arxiv.org/abs/2605.24323}
}

@article{Parshin_Function_Fields,
    author  = {Parshin, Alexey Nikolaevich},
    title   = {Algebraic curves over function fields. {I}},
    journal = {Mathematics of the USSR-Izvestiya},
    year    = {1968},
    volume  = {2},
    number  = {5},
    pages   = {1145--1170},
    doi     = {10.1070/IM1968v002n05ABEH000723}
}

@article{Arakelov_Fixed_Degeneracies,
    author  = {Arakelov, Suren Yurievich},
    title   = {Families of algebraic curves with fixed degeneracies},
    journal = {Mathematics of the USSR-Izvestiya},
    year    = {1971},
    volume  = {5},
    number  = {6},
    pages   = {1277--1302},
    doi     = {10.1070/IM1971v005n06ABEH001235}
}

@article{VZ_Isotriviality,
    author  = {Viehweg, Eckart and Zuo, Kang},
    title   = {On the isotriviality of families of projective
               manifolds over curves},
    journal = {Journal of Algebraic Geometry},
    year    = {2001},
    volume  = {10},
    number  = {4},
    pages   = {781--799}
}

@article{VZ_Shimura_Curves,
    author  = {Viehweg, Eckart and Zuo, Kang},
    title   = {A characterization of certain {Shimura} curves
               in the moduli stack of abelian varieties},
    journal = {Journal of Differential Geometry},
    year    = {2004},
    volume  = {66},
    number  = {2},
    pages   = {233--287},
    doi     = {10.4310/jdg/1102538611}
}

@article{KT_Arakelov,
    author  = {Kov{\'a}cs, S{\'a}ndor J. and Taji, Behrouz},
    title   = {{Arakelov} inequalities in higher dimensions},
    journal = {Journal f{\"u}r die reine und angewandte Mathematik},
    year    = {2024},
    volume  = {806},
    pages   = {115--145},
    doi     = {10.1515/crelle-2023-0075}
}

@article{BBvB_Birationally_Isotrivial,
    author  = {Bogomolov, Fedor A. and B{\"o}hning, Christian
               and Graf von Bothmer, Hans-Christian},
    title   = {Birationally isotrivial fiber spaces},
    journal = {European Journal of Mathematics},
    year    = {2016},
    volume  = {2},
    number  = {1},
    pages   = {45--54},
    doi     = {10.1007/s40879-015-0037-5}
}

@misc{HLZ_Maximal_Destabilization,
    author        = {Hu, Tianzhi and L{\"u}, Xin and Zuo, Kang},
    title         = {Maximal destabilization of direct image sheaves,
                     {Arakelov} equality and {Kobayashi} geodesics},
    year          = {2026},
    eprint        = {2611.39609},
    archivePrefix = {arXiv},
    note          = {arXiv:2611.39609},
    url           = {https://arxiv.org/abs/2611.39609}
}

\end{document}